\documentclass[12pt, reqno]{amsart}

\usepackage[top=1in, bottom=1in, left=1.2in, right=1.2in]{geometry}

\usepackage{amsmath, amsthm, amssymb}

\usepackage{enumerate}
\usepackage{url}
\usepackage{fancyvrb}
\usepackage{booktabs}
\usepackage[table]{xcolor}
\usepackage{caption}
\usepackage{longtable}
\usepackage{enumitem}
\usepackage{hyperref}

\newtheorem{introtheorem}{Theorem}

\newtheorem{thm}{Theorem}[section]
\newtheorem{lemma}[thm]{Lemma}
\newtheorem{prop}[thm]{Proposition}

\theoremstyle{definition}
\newtheorem{defn}[thm]{Definition}
\newtheorem{example}[thm]{Example}

\theoremstyle{remark}
\newtheorem{remark}[thm]{Remark}
\numberwithin{equation}{section}

\def\lam{{\lambda}}

\def\eps{\varepsilon}
\def\epsilon{\eps}

\def \le {\leqslant} \def\ge{\geqslant}

\def\d{{\,{\rm d}}}

\def \spl {\mathrm{spl}}

\def \bC {\mathbb C}

\def \bF {\mathbb F}

\def \bP {\mathbb P}
\def \bQ {\mathbb Q}
\def \bR {\mathbb R}
\def \bZ {\mathbb Z}

\def \Vol {{\mathrm{Vol}}}

\renewcommand{\geq}{\ge}
\renewcommand{\leq}{\le}

\begin{document}

\title{Counting $D_4$ quartic polynomials}

\subjclass[2020]{11R32 (primary); 11C08, 11D45 (secondary)}

\keywords{Arithmetic statistics, Galois theory}

\author[Anderson, Chow, Dietmann, Hokken, Koymans]{Theresa C. Anderson \and Sam Chow \and Rainer Dietmann \and David Hokken \and Peter Koymans}

\address{Department of Mathematical Sciences, Carnegie Mellon University: Wean Hall, Hammerschlag Dr., Pittsburgh, PA 15213, USA}
\email{tanders2@andrew.cmu.edu}

\address{Mathematics Institute, Zeeman Building, University of Warwick, Coventry CV4 7AL, United Kingdom}
\email{Sam.Chow@warwick.ac.uk}

\address{Department of Mathematics, Royal Holloway, University of London\\
Egham TW20 0EX, United Kingdom}
\email{Rainer.Dietmann@rhul.ac.uk}

\address{Max-Planck-Institut f\"ur Mathematik, Vivatsgasse 7, D-53111 Bonn, Germany}
\email{hokken@mpim-bonn.mpg.de}

\address{Mathematisch Instituut, Postbus 80.010, 3508 TA Utrecht, Netherlands}
\email{p.h.koymans@uu.nl}

\begin{abstract} 
We give an asymptotic formula for the number of tuples $(a, b, c, d, e) \in ([-H, H] \cap \bZ)^5$ such that the polynomial
$$
f(x) = ax^4 + bx^3 + cx^2 + dx + e
$$
is irreducible with Galois group $D_4$. This is the first transitive, non-$S_n$ Galois group for which such an asymptotic formula has been determined. 
\end{abstract}

\maketitle
\begin{quotation}
`It's no use going back to yesterday, because I was a different person then.'
\flushright{--- Lewis Carroll}
\end{quotation}

\section{Introduction}

\subsection*{Main result and related work} 
Let 
\begin{equation}
\label{GenQuart}
f = aX^4 + bX^3 + cX^2 + dX + e = a \prod_{j=1}^4 (X-\alpha_j) \in \bZ[X]
\end{equation}
be an integral quartic polynomial satisfying $a \neq 0$ and \mbox{$|a|, |b|, |c|, |d|, |e| \leq H$}. For a transitive subgroup $G$ of $S_4$, denote the number of such polynomials $f$ that are irreducible with Galois group $G$ by $N_{4, G}(H)$. Our main result is the following asymptotic for the number of $D_4$ quartic polynomials.

\begin{introtheorem}
\label{thm:main}
We have 
\begin{equation*}
N_{4, D_4}(H) = \left(\frac{4\Vol(\mathcal{S}_1^-)}{\pi \zeta(3)} + \frac{\Vol(\widetilde{\mathcal{S}}_1^+)}{2\zeta(3)}\right) H^3 \log{H} + O(H^3 \sqrt{\log{H}}), 
\end{equation*}
where $\Vol(\mathcal{S}_1^-)$ and $\Vol(\widetilde{\mathcal{S}}_1^+)$ are positive constants given in \eqref{eq:V-} and \eqref{eq:V+}. 
\end{introtheorem}

\noindent Previously, Chow and Dietmann \cite{CD2020} showed that the monic analogue $N^*_{4,D_4}(H)$ (i.e., where we restrict the count to those $f$ with $a=1$) is $\asymp H^2 (\log H)^2$, but were not able to establish an asymptotic formula. Apart from the monic $D_4$ count, the only known order of magnitude result for a transitive, non-$S_n$ group is the monic $C_3$ count $N^*_{3,C_3}(H) \asymp H(\log{H})^3$, as recently proven by Wang and Xiao \cite[Theorem~1.7]{WX2026} (correcting a mistake in \cite{Xiao2022}). Bhattacharya and O'Desky \cite{BD} proved an asymptotic for $C_3$ cubics of the form $X^3-X^2+aX+b$ for the height function $\max\{|a|^{1/2}, |b|^{1/3}\} \leq H$. Theorem~\ref{thm:main} is the first of its kind in establishing the leading term asymptotic for a transitive, non-$S_n$ group in either the standard monic or non-monic setup. For the state of the art regarding the related count of degree $n$ polynomials with Galois group $G \neq S_n$, we refer to \cite{Bhargava} and \cite{ACDHKLOSS} and references therein.

The proof of Theorem~\ref{thm:main} relies on a relation between the reducibility of a \emph{cubic resolvent} $R_f$ of $f$, and the decomposability of certain \emph{ternary quadratic forms} $F$ associated to $f$. We may also use this relation to study quartic polynomials as in \eqref{GenQuart} of height $\leq H$ that factor as the product of two irreducible quadratics. A general result by Dubickas \cite[Lemma~6]{Dubickas2016} yields that the number of such quartics is $\asymp H^3 \log{H}$. We show that only reducible $V_4$ quartics, whose count with height $\leq H$ we denote by $N_{V_4}^{\textup{reducible}}(H)$, have non-negligible contribution, and specify the implicit constant:
\begin{introtheorem}
\label{thm:V4-intransitive}
We have
\begin{equation*}
N_{V_4}^{\textup{reducible}}(H) = \frac{\Vol(\widetilde{\mathcal{S}}_1^+)}{2\zeta(3)} H^3 \log{H} + O(H^3)
\end{equation*}
where $\Vol(\widetilde{\mathcal{S}}_1^+)$ is the positive constant given in \eqref{eq:V+}. 
\end{introtheorem}

The aforementioned relation between reducible resolvents and decomposable ternary quadratic forms is not new (see Remark~\ref{rem:fieldrelation}), but its development and use to count $D_4$ quartic polynomials is, and we explain this in the following subsection.

\subsection*{Cubic resolvents and ternary quadratic forms} 
There are various essentially equivalent definitions of the resolvent cubic of a quartic; dividing $f$ by $a$, one such auxiliary polynomial is
\begin{equation*}
 r_f(X) = X^3 - \frac{c}{a} X^2 + \Big(\frac{bd}{a^2}-\frac{4e}{a}\Big)X - \Big(\frac{b^2e}{a^3} - \frac{4ce}{a^2} + \frac{d^2}{a^2}\Big),
\end{equation*}
see \cite[Chapter 13]{Cox}. Recall that when $f$ is irreducible, we have \mbox{$G_f \not \ge A_4$,} equivalently $G_f \in \{ D_4, V_4, C_4 \}$, if and only if $r_f(X)$ has a root in $\bQ$; that is, if and only if the polynomial
$$
R_f(X) := a^3 r_f(X/a) = X^3 - cX^2 + (bd-4ae)X - (b^2e - 4ace + ad^2) \in \bZ[X]
$$
has a rational --- in fact, integer --- root. The roots $\beta_1, \beta_2, \beta_3$ of $R_f$ can be expressed in terms of $a$ and the $\alpha_j$ as
\begin{equation}
\label{eq:roots of R_f}
\beta_1 = a(\alpha_1 \alpha_2 + \alpha_3 \alpha_4), \quad \beta_2 = a(\alpha_1 \alpha_3 + \alpha_2 \alpha_4), \quad \beta_3 = a(\alpha_1 \alpha_4 + \alpha_2 \alpha_3).
\end{equation}
Note that $\beta_1 + \beta_2 + \beta_3 = c$. Now fix $x \in \bC$ and define $y = c-x$. Eliminating $c$ from the quantity $4a R_f(x)$, we obtain the striking identity
\begin{equation}
\label{eq:Desnanot-Jacobi}
4aR_f(x) = (x^2 - 4 a e)(b^2 - 4 a y) - (x b - 2 a d)^2 = 2a \begin{vmatrix}
2a & b & x \\
b & 2y & d \\
x & d & 2e
\end{vmatrix}.
\end{equation}
In other words, the resolvent $R_f$ vanishes at an \emph{integer} $x$ if and only if the determinant of the integral symmetric matrix on the right-hand side of \eqref{eq:Desnanot-Jacobi} vanishes --- equivalently, the ternary quadratic form
\begin{equation}
\label{eq:Fcoeffs}
F(x_0,x_1,x_2) = ax_0^2 + bx_0x_1 + x x_0x_2 + yx_1^2 + dx_1x_2 + ex_2^2 \in \bZ[x_0, x_1, x_2]
\end{equation}
decomposes over $\overline{\bQ}$. Schmidt \cite[Theorem 4]{Sch1995c} gave an asymptotic for the number of decomposable integral ternary quadratic forms \eqref{eq:Fcoeffs} with $|a|, |b|, |x|, |y|, |d|, |e| \leq H$ of the form $cH^3 \log{H} + O(H^3 \sqrt{\log{H}})$. However, in our setup, we require an asymptotic of the number of integral decomposable forms $F$ in the skew box $|a|, |b|, |d|, |e|, |x+y| \leq H$ and $a \neq 0$. It turns out that Schmidt's work actually allows for counting in such boxes, which we develop herein. Our recourse to Schmidt's work bears similarity to Derenthal's \cite{Der}.

Note that $R_f$ has at most three (integral) zeroes, so there may be up to three ternary quadratic forms on the right-hand side of \eqref{eq:Desnanot-Jacobi} that give rise to the same polynomial $f$. However, the resolvent of a $D_4$ polynomial has exactly one rational root by the Kappe--Warren criterion \cite{KW1989}. Over-counting forms will not be problematic, since polynomials with Galois groups $V_4$ and $C_4$ in their transitive actions, and $C_2$ in various intransitive actions, contribute (with multiplicity) to our count, but --- as we show --- only negligibly.

\begin{remark} 
The second equality in \eqref{eq:Desnanot-Jacobi} is an instance of the Dodgson condensation identity. This identity is better known as the Desnanot--Jacobi identity, just as Dodgson is better known as Lewis Carroll. The first equality in \eqref{eq:Desnanot-Jacobi} for $a=1$ was exploited in \cite{CD2020} in a more ad-hoc way.
\end{remark}

\begin{remark}
\label{rem:fieldrelation}
The connection to counting $D_4$ quartic polynomials via the Desnanot--Jacobi identity is indeed related to breakthrough works on counting fields such as \cite{Bha2005}, \cite[Chapter 4]{Wood}, and \cite{ASVW}. The family of ternary quadratic forms that we study is actually a \emph{pencil of conics}, equivalently, the one-parameter projective family where $F(x_0,x_1,x_2) = 0$.  A brief discussion appears later in the paper, see Remark \ref{rBhargava}. 
\end{remark}

\subsection*{Organisation}
In \S\ref{TQF}, we work out the relation between cubic resolvents and ternary quadratic forms in more detail, and provide an identity relating the count of decomposable quadratic forms and weighted counts of quartic polynomials with certain Galois groups and splitting types. In \S\ref{sec:propositions}, we show how Theorem~\ref{thm:main} follows from the four main Propositions~\ref{prop:reducibles}--\ref{prop:decomposableforms}. The first three of these propositions correspond to the contributions of reducibles, of $V_4$ and $C_4$, and of degenerate forms; these are covered in \S\ref{sec:reducibles}, \S\ref{sec:V4C4}, and \S\ref{sec:degenerate}, respectively. In \S\ref{Decomp}, we show how the asymptotic count of decomposable ternary quadratic forms in our skewed box is derived from Schmidt's work \cite{Sch1995c}. Finally, \S \ref{sec:V4-intransitive} provides the proof of Theorem~\ref{thm:V4-intransitive}.

\subsection*{AI statement}
The second equality in \eqref{eq:Desnanot-Jacobi} was found in April 2026 with a single prompt using Google Gemini 2.5 Flash. 
The content of \S\ref{sec:V4C4} was significantly reworked after Claude Opus 5.5 caught an error in an earlier version; we follow here the fix suggested by Claude Opus 5.5. The equality \eqref{eq:VolTVolS1} and its proof are due to GPT-6.2 Astra. Other than that, AI was used only for proofreading.
 
\subsection*{Acknowledgements}
We thank the Mathematisches Forschungsinstitut Oberwolfach for favourable working conditions. 

\subsection*{Funding}
TCA was partially supported by NSF CAREER DMS-2237937.
SC is supported by a grant of use from OpenAI as part of the ``ChatGPT for Academic Researchers'' programme.
DH was partially supported by the Dutch Research Council (NWO) with grant ID \url{https://doi.org/10.61686/KSSRZ50822}.
PK gratefully acknowledges the support of the Dutch Research Council (NWO) through the Veni grant ``New methods in arithmetic statistics'' with grant ID \url{https://doi.org/10.61686/XKGBH05606}.
PK's research is co-funded by the European Union (ERC, CEDE, 101292568). 
Views and opinions expressed are however those of the author(s) only and do not necessarily reflect those of the European Union or the European Research Council. 
Neither the European Union nor the granting authority can be held responsible for them.

\subsection*{Rights}
For the purpose of open access, the authors have applied a Creative Commons Attribution (CC-BY) licence to any Author Accepted Manuscript version arising from this submission.

\section{Ternary quadratic forms and quartic polynomials}
\label{TQF}
Let $F(x_0, x_1, x_2) = \sum a_{ij} x_i x_j \in \bZ[x_0, x_1, x_2]$ be a decomposable quadratic form --- that is, there are $G, H \in \overline{\bQ}[x_0, x_1, x_2]$, both of degree at least $1$, such that $F = GH$. In fact, the forms $G$ and $H$ are defined over some quadratic extension $K/\bQ$ that depends on $F$. If $F$ does not decompose over $\bQ$ then, up to a multiplicative constant, we may pick $H$ to be the Galois conjugate of $G$; that is, 
\begin{equation}
\label{eq:F factors}
F = rGH, \qquad G = \sum_{i=0}^2 \alpha_i x_i, \qquad H = \sum_{i=0}^2 \alpha_i' x_i,
\end{equation}
where $\alpha_i'$ is the Galois conjugate of $\alpha_i$ and $r \in \bQ^{\times}$ is some constant.
Note that $G$ and $H$ are defined uniquely up to scaling.

Assuming $a_{00} \neq 0$, we may associate with $F$ the quartic polynomial
\begin{equation}
\label{eq:fF}
f(X) := f_F(X) := F(X^2, X, 1) = a_{00} X^4 + a_{01} X^3 + (a_{02} + a_{11}) X^2 + a_{12} X + a_{22}.
\end{equation}
We explore the relation between the factorisations of $F$ and of $f$.

\begin{remark}
\label{rem:FoverQfred}
If $F = rGH$ decomposes over $\bQ$, then $f=rG(X^2,X,1)H(X^2,X,1)$ is reducible.
\end{remark}

\begin{example}
\label{rem:problems}
Consider the polynomial
\begin{equation*}
f = (X^2+1)(X^2+4) = (X^2 + 3iX - 2)(X^2-3iX-2)
\end{equation*}
and the two quadratic forms 
\begin{align*}
F_1 &= (x_0 + 3ix_1 - 2x_2)(x_0 - 3ix_1 - 2x_2) = x_0^2 - 4x_0x_2 + 9x_1^2 + 4x_2^2, \\
F_2 &= (x_0 + x_2)(x_0 + 4x_2) = x_0^2 + 5x_0x_2 + 4x_2^2.
\end{align*}
Then $f = F_1(X^2, X, 1) = F_2(X^2, X, 1)$. We conclude the following:
\begin{enumerate}
 \item If a quadratic form $F$ decomposes, but not over $\bQ$ (as $F_1$ above), the polynomial $f = F(X^2, X, 1)$ may still be reducible over $\bQ$.
 \item The map $F \mapsto f_F$ is not injective, even with the domain restricted to the decomposables, and up to scaling.
\end{enumerate}
\end{example}
Following up on the non-injectivity, we prove the following.
\begin{prop}
\label{prop:fF}
The map 
\begin{equation*}
F \mapsto (f_F, a_{02})
\end{equation*}
is a bijection between integral ternary quadratic forms $F = \sum_{0 \leq i \leq j \leq 2} a_{ij} x_i x_j \in \bZ[x_0, x_1, x_2]$ with $a_{00} \neq 0$ that decompose over $\overline{\bQ}$, and pairs $(f,x)$ consisting of a quartic polynomial $f \in \bZ[X]$ and an integer root $x$ of its resolvent $R_f$.

Hence the number of distinct such $F$ such that $f_F = f$ equals the number of distinct integer roots of $R_f$. Using the notation of \eqref{GenQuart} and \eqref{eq:roots of R_f}, the forms $F \in \bZ[x_0,x_1,x_2]$ with $f_F = f$ are among $F_1, F_2, F_3 \in \overline{\bQ}[x_0, x_1, x_2]$, where
\begin{align*}
F_1 &= a(x_0-(\alpha_1+\alpha_2)x_1 + \alpha_1\alpha_2 x_2)(x_0-(\alpha_3+\alpha_4)x_1 + \alpha_3\alpha_4 x_2) \\
&= ax_0^2 + bx_0x_1 + \beta_1 x_0x_2 + (\beta_2+\beta_3)x_1^2 + dx_1x_2 + ex_2^2, \\
F_2 &= a(x_0-(\alpha_1+\alpha_3)x_1 + \alpha_1\alpha_3 x_2)(x_0-(\alpha_2+\alpha_4)x_1 + \alpha_2\alpha_4 x_2) \\
&= ax_0^2 + bx_0x_1 + \beta_2 x_0x_2 + (\beta_1+\beta_3)x_1^2 + dx_1x_2 + ex_2^2, \\
F_3 &= a(x_0-(\alpha_1+\alpha_4)x_1 + \alpha_1\alpha_4 x_2)(x_0-(\alpha_2+\alpha_3)x_1 + \alpha_2\alpha_3 x_2) \\
&= ax_0^2 + bx_0x_1 + \beta_3 x_0x_2 + (\beta_1+\beta_2)x_1^2 + dx_1x_2 + ex_2^2.
\end{align*}
\end{prop}

\begin{proof}
The map $F = \sum a_{ij} x_i x_j \mapsto (f_F, a_{02})$ is well-defined, because $F$ is decomposable if and only if the associated symmetric matrix
\begin{equation}
\label{eq:MF}
M_F := \begin{pmatrix}
 2a_{00} & a_{01} & a_{02} \\
 a_{01} & 2a_{11} & a_{12} \\
 a_{02} & a_{12} & 2a_{22}
\end{pmatrix}
\end{equation}
has determinant $\det(M_F) = 2R_{f_F}(a_{02}) = 0$ by \eqref{eq:Desnanot-Jacobi} and the fact that $a_{00} \neq 0$.

For injectivity, let $F$ be such that $f_F = f$, so that in particular $a_{00} \neq 0$. From \eqref{eq:fF} we see that $a_{00}$, $a_{01}$, $a_{12}$, $a_{22}$ and $a_{02} + a_{11}$ are fixed. Thus given $(f,x)$, both $a_{02} = x$ and $a_{11} = (a_{02} + a_{11})-x$ are fixed as well, so that only one form $F$ is sent to $(f,x)$ under the map of the proposition statement.

For surjectivity, given $(f, x)$ with $f$ as in \eqref{GenQuart}, the form $F$ from \eqref{eq:Fcoeffs} maps to $(f,x)$ under the map of the proposition statement. This form is decomposable because the associated symmetric matrix has vanishing determinant per \eqref{eq:Desnanot-Jacobi}. 

For the last part of the proposition statement, it suffices to observe the equalities 
$$
F_1(X^2,X,1) = F_2(X^2,X,1) = F_3(X^2,X,1) = f
$$
and that the number of distinct $F_j$ with integer coefficients equals the number of distinct integer roots of $R_f$.
\end{proof}

\begin{example}
Following Proposition~\ref{prop:fF}, there should be a third decomposable form $F_3$ such that the polynomial $f = (X^2+1)(X^2+4)$ from Example~\ref{rem:problems} has $f = f_{F_3}$, since $R_f(X) = (X-5)(X-4)(X+4)$ has three rational roots. The above shows that this third form is $F_3 = x_0^2 + 4x_0 x_2 + x_1^2 + 4x_2^2 = (x_0 - i x_1 + 2x_2)(x_0 + ix_1 + 2x_2)$. 
\end{example}

In the remaining part of this section, we elaborate on the bijection outlined in Proposition~\ref{prop:fF}, and translate it to a counting statement that separates the decomposability over $\bQ$ and over a quadratic extension $K/\bQ$. 

\begin{lemma}
\label{lem:red-quartic-red-resolvent}
Let $f$ be a reducible quartic polynomial. If the resolvent $R_f(X)$ is reducible over $\bQ$, then $f$ has a quadratic divisor (which might be reducible).
\end{lemma}

\begin{proof}
We show the contrapositive. If $f$ has an irreducible cubic factor $g$, then the Galois group of $f$ contains a 3-cycle $\sigma$ that cyclically permutes the three roots of $g$, say $\sigma = (\alpha_2 \, \alpha_3 \, \alpha_4)$. Then $\sigma$ also cyclically permutes the three distinct roots $\beta_1$, $\beta_2$ and $\beta_3$ of $R_f$ (see \eqref{eq:roots of R_f} and use that the $\alpha_j$ are all distinct).
\end{proof}

\begin{defn}
Consider a polynomial $f \in \bZ[X]$ of degree $n$ that factors over $\bQ$ into irreducibles as $\prod_{j=1}^r g_j^{e_j}$ with $\deg(g_j) = f_j$. Then the \emph{splitting type} $\spl(f)$ of $f$ is the formal expression $(f_1^{e_1} \cdots f_r^{e_r})$, where we order the entries first by largest $f_j$ and then by largest $e_j$.  
More generally, for positive integers $e_1, \ldots, e_r$ and $f_1, \ldots, f_r$, we call the expression $(f_1^{e_1} \cdots f_r^{e_r})$ ordered in the aforementioned way a \emph{splitting type for $n$} if $\sum_{j=1}^r e_j f_j = n$. 
\end{defn}

\begin{defn}
Let $n$ be a positive integer, $\lambda$ a splitting type for $n$, and $G$ an abstract group. Then we define
\begin{equation*}
S_{\lambda, G}(H) := \left\{ f = \sum_{j=0}^n a_j X^j \in \bZ[X] :
 \begin{array}{c}
 \spl(f) = \lambda, \, G_f = G , \, a_n \neq 0, \\
 \textup{and } |a_j| \leq H \textup{ for all } j
 \end{array}
\right\}
\end{equation*}
and set $N_{\lambda, G}(H) := \# S_{\lambda, G}(H)$. We also write $S_{\lambda}(H)$ and $N_{\lambda}(H)$ (respectively, $S_{G}(H)$ and $N_{G}(H)$) for the similar quantities where there is no restriction on the Galois group of $f$ (respectively, on the splitting type of $f$).
\end{defn}
For clarity, the Galois group $G_f$ here denotes the Galois group of the splitting field of $f$ over $\bQ$, which is well-defined as an abstract group also when $f$ is not squarefree. In the specific case that $f$ is a quartic, one can verify that the abstract group $G$ and the splitting type $\lambda$ together determine the action of $G$ on the roots of $f$ completely.

\begin{prop}
\label{prop:Y0HY1H}
Define
\begin{equation*}
Y^0(H) := \left\{ (a_{ij})_{0 \leq i \leq j \leq 2} \in \mathbb{Z}^6 :
 \begin{array}{c}
 F = \sum a_{ij} x_i x_j \textup{ decomposes} \\ \textup{over } \bQ \textup{ and } a_{00} \neq 0 \textup{ and} \\
 |a_{00}|, |a_{22}|, |a_{01}|, |a_{12}|, |a_{02}+a_{11}| \leq H
 \end{array}
\right\}
\end{equation*}
and
\begin{equation*}
Y^1(H) := \left\{ (a_{ij})_{0 \leq i \leq j \leq 2} \in \mathbb{Z}^6 :
 \begin{array}{c}
 F = \sum a_{ij} x_i x_j \textup{ decomposes over} \\ \textup{a quadratic extension } K/\mathbb{Q} \\ \textup{ but not over } \bQ \textup{ and } a_{00} \neq 0 \textup{ and} \\
 |a_{00}|, |a_{22}|, |a_{01}|, |a_{12}|, |a_{02}+a_{11}| \leq H
 \end{array}
\right\}.
\end{equation*}
Then
\begin{align*}
\# Y^0(H) &= N_{2^2, C_2}(H) + N_{2 \, 2, V_4}(H) + N_{2 \, 2, C_2}(H) + N_{2 \, 1^2, C_2}(H) \\ 
&\qquad + N_{2 \, 1 \, 1, C_2}(H) + N_{1^4, C_1}(H) + N_{1^3 \, 1, C_1}(H) + 2N_{1^2 \, 1^2, C_1}(H) \\
&\qquad + 2N_{1^2\, 1\, 1, C_1}(H) + 3N_{1 \, 1\, 1\, 1, C_1}(H)
\end{align*}
and
\begin{align*}
\# Y^1(H) &= N_{4, D_4}(H) + N_{4, C_4}(H) + 3N_{4, V_4}(H) + N_{2^2, C_2}(H) + 2N_{2\, 2, C_2}(H) 
\\ &\qquad 
+ N_{2\, 1^2, C_2}(H).
\end{align*}
\end{prop}
\begin{remark}
The proof of Theorem~\ref{thm:main} does not require the exact equalities given in Proposition~\ref{prop:Y0HY1H}. Rather, writing $N^!(H)$ for the number of reducible quartics of height $\leq H$ with reducible resolvent that do not have $V_4$ as Galois group, it suffices to show that 
$$
\# Y^1(H) = N_{4, D_4}(H) + O(N_{4, C_4}(H) + N_{4, V_4}(H) + N^!(H)),
$$
which may be done without enumerating all splitting types and counting how many corresponding ternary quadratic forms yield a given quartic polynomial. However, to illustrate the theory developed in this section, and to emphasise the bijective correspondence of Proposition~\ref{prop:fF}, we prove here the more precise statements of Proposition~\ref{prop:Y0HY1H}.
\end{remark}

\begin{proof}
Given a quartic $f$ with reducible cubic resolvent, Proposition~\ref{prop:fF} shows how to produce the quadratic form(s) $F$ with $f = f_F$. Denote by $m_0(f)$ the number of quadratic forms $F \in \bZ[x_0, x_1, x_2]$ with $f_F = f$ that decompose over $\bQ$. Similarly, let $m_1(f)$ denote the number of quadratic forms $F \in \bZ[x_0, x_1, x_2]$ with $f_F = f$ that decompose over some quadratic extension $K/\bQ$, but not over $\bQ$. We then have
\begin{align*}
\# Y^0(H) = \sum_{f: |f| \leq H, a \neq 0} m_0(f), \qquad 
\# Y^1(H) = \sum_{f: |f| \leq H, a \neq 0} m_1(f).
\end{align*}

We first show that the values of $m_0(f)$ and $m_1(f)$ only depend on the splitting type $\lam$ and the Galois group $G$ of $f$, so that we may write $m_j(\lambda, G) := m_j(f)$. To prove this, note that the action of $G$ on the roots $\alpha_j$ of $f$ determines the action of $G$ on the roots $\beta_j$ of $R_f$, and hence determines the number of rational roots of $R_f$ and $\spl(R_f)$. In other words, it determines the number of distinct quadratic forms $F \in \bZ[x_0, x_1, x_2]$ with $f = f_F$. Next, recall that any such $F$ is among the three quadratic forms $F_1$, $F_2$ and $F_3$ defined in Proposition~\ref{prop:fF}, and the explicit action of $G$ on the $\alpha_j$ allows one in each case to study the decomposition behaviour of $F$. As we discuss below, this leads to the overview in Table~\ref{tab:splitting types}. Since
\begin{align*}
\# Y^0(H) = \sum_{(\lambda, G)} m_0(\lambda, G) N_{\lambda, G}(H), \qquad 
\# Y^1(H) = \sum_{(\lambda, G)} m_1(\lambda, G) N_{\lambda, G}(H),
\end{align*}
the results in Table~\ref{tab:splitting types} imply the proposition.

\begin{table}[t!] 
\centering
\begin{tabular}{ccc} 
\toprule
$(\spl(f), G_f)$ & $\spl(R_f)$ & $(m_0, m_1)$ \\
\midrule
$(4, D_4)$ & $(2\, 1)$ & $(0,1)$ \\
$(4, C_4)$ & $(2\, 1)$ & $(0,1)$ \\
$(4, V_4)$ & $(1\, 1\, 1)$ & $(0,3)$ \\
$(2^2, C_2)$ & $(1^2\, 1)$ & $(1,1)$ \\
$(2\, 2, V_4)$ & $(2\, 1)$ & $(1,0)$ \\
$(2\, 2, C_2)$ & $(1\, 1\, 1)$ & $(1,2)$ \\
$(2\, 1^2, C_2)$ & $(1^2\, 1)$ & $(1,1)$ \\
$(2\, 1\, 1, C_2)$ & $(2\, 1)$ & $(1,0)$ \\
$(1^4, C_1)$ & $(1^3)$ & $(1,0)$ \\
$(1^3\, 1, C_1)$ & $(1^3)$ & $(1,0)$ \\
$(1^2\, 1^2, C_1)$ & $(1^2 \, 1)$ & $(2,0)$ \\
$(1^2\, 1\, 1, C_1)$ & $(1^2\, 1)$ & $(2,0)$ \\
$(1\, 1\, 1\, 1, C_1)$ & $(1\, 1\, 1)$ & $(3,0)$ \\
\bottomrule
\end{tabular}
\caption{Splitting types and Galois groups for quartic polynomials with reducible resolvent, together with the splitting type of the corresponding resolvent and the number of quadratic forms that decompose over $\bQ$, and over $K$ but not $\bQ$, respectively.}
\label{tab:splitting types}
\end{table}

Let us give a few explicit examples of a computation of $m_0, m_1$. Writing elements of the full symmetric group $S_4$ in terms of permutations, they act on the zeroes $\alpha_j$ of $f$ by permuting the indices. Write $s = (1 \, 2 \, 3 \, 4)$, $t_1 = (1 \, 2)(3 \, 4)$, and $t_3 = (1 \, 4)(2 \, 3)$. Then $s$ fixes $\beta_2$ and interchanges $\beta_1$ and $\beta_3$; and the permutations $t_1$ and $t_3$ fix each $\beta_j$. 

First, when $f$ is irreducible, then no $F$ with $f = f_F$ decomposes over $\bQ$ (see Remark~\ref{rem:FoverQfred}). Hence $m_0 = 0$ and $m_1$ is the number of rational roots of $R_f$. Computing the actions of $D_4 = \langle s, t_3 \rangle$, of $C_4 = \langle s \rangle$ and of $V_4 = \langle t_1, t_3 \rangle$ on the $\beta_j$ yields the splitting types of $R_f$ claimed in Table~\ref{tab:splitting types}.

Lastly, we consider the case that $f$ is reducible and has reducible resolvent. Then Lemma~\ref{lem:red-quartic-red-resolvent} says that such $f$ must have a quadratic divisor, and one may check that the list of splitting types of $f$ is as in Table~\ref{tab:splitting types}. 

When $f$ has Galois group $C_1$, then regardless of its splitting type, the $\alpha_j$ and $\beta_j$ are rational, so the complete set of $F$ with $f = f_F$ is $\{F_1, F_2, F_3\}$, where the $F_j$ are as in Proposition~\ref{prop:fF}. 

The intransitive action of $V_4$ and the action of $C_2$ on a polynomial of splitting type $(2\, 1\, 1)$ both fix the pairs $\{1,2\}$ and $\{3,4\}$, so they both fix precisely $F_1$ and its factors. Hence $m_0=1$ and $m_1=0$ in these cases.

When $(\lambda, G) = (2^2, C_2)$, we may write $\alpha_1 = \alpha_3$ and $\alpha_2 = \alpha_4$ and $C_2$ interchanges $\alpha_1$ and $\alpha_2$. Therefore $R_f$ has a double rational root. Furthermore, we have $F_1 = F_3 \neq F_2$; whereas the factors of $F_1$ are fixed by the action of $G$, the factors of $F_2$ are interchanged. This proves $m_0=m_1=1$.

Similar proofs demonstrate the remaining cases $(\lambda, G) = (2\, 2, C_2)$ and $(\lambda, G) = (2\, 1^2, C_2)$.
\end{proof}

\section{Main propositions and the deduction of Theorem~\ref{thm:main}}
\label{sec:propositions}

Proposition~\ref{prop:Y0HY1H} relates the count of $D_4$-quartic polynomials to certain decomposable ternary quadratic forms with nonvanishing ``leading coefficient'' $a_{00}$; these are counted by $\# Y^1(H)$. 
In this section, we formulate four propositions that will be proved in \S\S \ref{sec:reducibles}--\ref{Decomp}. Together, these yield Theorem~\ref{thm:main}, as we conclude at the end of this section. For the proof of Theorem~\ref{thm:V4-intransitive}, we refer to \S \ref{sec:V4-intransitive}.

The first two propositions below show that quartics contributing to $\# Y^1(H)$, but that do not have Galois group $D_4$, amount to $\ll H^3 \sqrt{\log{H}}$.

\begin{prop}[Contribution of reducibles]
\label{prop:reducibles}
As $H \rightarrow \infty$, there holds
$$
N_{2 \, 2, C_2}(H) + N_{2 \, 1^2, C_2}(H) + N_{2^2, C_2}(H) \ll H^3.
$$
\end{prop}

\begin{prop}[Contribution of $V_4$ and $C_4$]
\label{prop:V4C4}
As $H \rightarrow \infty$, there holds
$$
N_{4, C_4}(H) + N_{4, V_4}(H) \ll H^3 \sqrt{\log H}.
$$
\end{prop}

Let $\hat{Y}^1(H)$ be the set $Y^1(H)$ without the nondegeneracy condition $a_{00} \neq 0$, that is,
\begin{equation}
\label{eq:hatY1H}
\hat{Y}^1(H) := \left\{ (a_{ij})_{0 \leq i \leq j \leq 2} \in \mathbb{Z}^6 :
 \begin{array}{c}
 F = \sum a_{ij} x_i x_j \textup{ decomposes over} \\ \textup{a quadratic extension } K/\mathbb{Q} \\ \textup{ but not over } \bQ \textup{ and} \\
 |a_{00}|, |a_{22}|, |a_{01}|, |a_{12}|, |a_{02}+a_{11}| \leq H
 \end{array}
\right\}.
\end{equation}
Schmidt \cite{Sch1995c} counts ternary quadratic forms without the nondegeneracy condition $a_{00} \neq 0$, and so our proof of the asymptotic for $\# Y^1(H)$ proceeds via a count of $\# \hat{Y}^1(H)$. This is the content of the next two propositions.

\begin{prop}[Contribution of degenerate forms]
\label{prop:degenerateforms}
As $H \rightarrow \infty$, there holds
$$
\# \hat{Y}^1(H) = \# Y^1(H) + O(H^{3}).
$$
\end{prop}

\begin{prop}[Asymptotic of $\# \hat{Y}^1(H)$]
\label{prop:decomposableforms}
We have
$$
\# \hat{Y}^1(H) = \left(\frac{4\Vol(\mathcal{S}_1^-)}{\pi \zeta(3)} + \frac{\Vol(\widetilde{\mathcal{S}}_1^+)}{2\zeta(3)}\right) H^3 \log{H} + O(H^3 \sqrt{\log{H}}),
$$
where $\Vol(\mathcal{S}_1^-)$ and $\Vol(\widetilde{\mathcal{S}}_1^+)$ are positive constants given in \eqref{eq:V-} and \eqref{eq:V+}. 
\end{prop}

\begin{proof}[Proof of Theorem~\ref{thm:main}]
Propositions~\ref{prop:degenerateforms} and \ref{prop:decomposableforms} together yield
\begin{equation*}
\# Y^1(H) = \left(\frac{4\Vol(\mathcal{S}_1^-)}{\pi \zeta(3)} + \frac{\Vol(\widetilde{\mathcal{S}}_1^+)}{2\zeta(3)}\right) H^3 \log{H} + O(H^3 \sqrt{\log{H}}).
\end{equation*}
On the other hand, Propositions~\ref{prop:Y0HY1H}, \ref{prop:reducibles}, and \ref{prop:V4C4} yield
\begin{equation*}
\# Y^1(H) = N_{4,D_4}(H) + O(H^3 \sqrt{\log{H}}).
\end{equation*}
Combining the two expressions for $\# Y^1(H)$ concludes the proof.
\end{proof}

\section{\texorpdfstring{Reducible $C_2$ quartics: proof of Proposition~\ref{prop:reducibles}}{Reducible C2 quartics: proof of Proposition~\ref{prop:reducibles}}}
\label{sec:reducibles}
The goal of this section is to prove Proposition~\ref{prop:reducibles}: this will be a direct consequence of Lemmas~\ref{lem:C2bound}, \ref{squarequad} and \ref{lem:Dubickas} below.

\begin{lemma}
\label{lem:C2tuples}
Fix a fundamental discriminant $D \neq 1$. The number of tuples $(a,b,c,d)$ with $|a|, |b|, |c| \ll H$ and $d \neq 0$ such that $b^2-4ac = d^2D$ is $O_\eps(H^{2+\eps}/\sqrt{|D|})$.
\end{lemma}

\begin{proof}
Since $b^2-4ac \ll H^2$, we have $1 \leq |d| \ll H/\sqrt{|D|}$. Fixing $b$ and $d$, a divisor bound tells us that there are at most $O(H^{\eps})$ many solutions $(a,c)$. Summing over $b$, we find that there are $O(H^{1+\eps})$ many solutions $(a,b,c)$. Finally, summing over $d$ gives the result.
\end{proof}

For $\ell(x) \in \bZ[x]$, let $\mathrm{H}(\ell)$ denote the maximal absolute value of the coefficients of $\ell$. In the next two lemmas, we use the notation $V_{r,i}$ for the set of polynomials $\ell(x) = a_r x^r + \cdots + a_0$ of degree $r$ with $2^{i-1} \leq \mathrm{H}(\ell) < 2^i$.

\begin{lemma}
\label{lem:C2bound}
We have $N_{2 \, 2, C_2}(H) \ll H^{2 + \varepsilon}$. 
\end{lemma}

\begin{proof}
Suppose $f = gh$. Since $\mathrm{H}(f) \asymp \mathrm{H}(g) \mathrm{H}(h)$, the coefficients of $g$ and $h$ are $O( H)$. Let $V_{2,i}(D)$ be the subset of polynomials $\ell$ in $V_{2,i}$ that factor over $\bQ(\sqrt{D})$ but not over $\bQ$. By Lemma~\ref{lem:C2tuples}, the cardinality of $V_{2,i}(D)$ is bounded by $2^{(2+\epsilon)i}/\sqrt{|D|}$. Furthermore, we have $g \in V_{2,i}(D)$ and $h \in V_{2,j}(D)$ for some $1 \leq i, j \leq \log_{2}(H) + C$ for some absolute constant $C>0$ and $i+j \leq \log_2(H) + C$ and for some $D \ll H^2$. Hence
\begin{align*}
N_{2 \, 2, C_2}(H) &\ll \sum_{1 \leq |D| \ll H^2} \
\sum_{1 \leq i + j \leq \log_{2}(H) + C} \# V_{2,i}(D) \# V_{2,j}(D) \\
&\ll \sum_{1 \leq |D| \ll H^2} \
\sum_{1 \leq i + j \leq \log_{2}(H) + C} \frac{2^{(2+\epsilon)(i+j)}}{|D|} \ll H^{2+\epsilon}. \qedhere
\end{align*}
\end{proof}

\begin{lemma}
\label{squarequad}
We have $N_{2^2, C_2}(H) \ll H^{3/2}$.
\end{lemma}

\begin{proof}
In this case, we have $f = k g^2$ with $k \in \bZ - \{0\}$ and $g \in \bZ[X]$ a primitive irreducible quadratic polynomial. Since $\mathrm{H}(f) \asymp |k| \cdot \mathrm{H}(g)^2$, the coefficients of $g$ are of size $O(\sqrt{H/|k|})$, whence,
\begin{equation*}
N_{2^2, C_2}(H) \ll \sum_{1 \leq |k| \leq H} \left(\frac{H}{|k|}\right)^{3/2} \ll H^{3/2}. \qedhere
\end{equation*}
\end{proof}

In light of Lemmas~\ref{lem:C2bound} and \ref{squarequad}, all that is needed to complete the proof of Proposition~\ref{prop:reducibles} is a bound on $C_2$ quartics of splitting type $(2 \, 1^2)$. These are handled by the following more general lemma, that we will also use when counting reducible $V_4$ quartics in \S \ref{sec:V4-intransitive}.

\begin{lemma}
\label{lem:Dubickas}
Let $N_{\ge 2 \textup{ lin}}(H)$ be the number of quartics $f$ as in \eqref{GenQuart} that have at least two (not-necessarily distinct) linear factors. Then $N_{\ge 2 \textup{ lin}}(H) \asymp H^3$.
\end{lemma}
\begin{proof}
See \cite[Lemma 6]{Dubickas2016}.
\end{proof}

\section{\texorpdfstring{Irreducible $V_4$ and $C_4$ quartics: Proof of Proposition~\ref{prop:V4C4}}{Irreducible V4 and C4 quartics: Proof of Proposition~\ref{prop:V4C4}}}
\label{sec:V4C4}
In this section, we show that the number of irreducible $V_4$ and $C_4$ quartics is $O(H^3 \sqrt{\log{H}})$, thereby proving Proposition~\ref{prop:V4C4}. By Table~\ref{tab:splitting types}, it suffices to count the $F \in Y^1(H)$ for which $f=f_F$ is irreducible with $G_f \in \{V_4, C_4\}$. Write, as usual,
\[
F(x_0, x_1, x_2) = a x_0^2 + y x_1^2 + e x_2^2 + b x_0x_1 + x x_0x_2 + d x_1x_2
\]
and suppose that $F$ factors as a product of linear forms over $K = \bQ(\sqrt{\delta})$ but not over $\bQ$, where $\delta \neq 1$ is squarefree. Throughout this section, we will write $\mathbf{x} = (x_0, x_1, x_2)$ and $\mathbf{v} = (v_0, v_1, v_2)$. We denote by $|\cdot|$ the Euclidean norm.

\subsection*{The parametrisation}
As $F$ does not factor over $\bQ$, the matrix $M_F$ in \eqref{eq:MF} has rank $2$, so $\ker(M_F)$ is spanned by some primitive  vector $\mathbf{v} = (v_0, v_1, v_2) \in \bZ^3$. Since $F(\mathbf{x}) = \frac{1}{2} \mathbf{x}^{\mathrm{T}} M_F \mathbf{x}$ and $M_F \mathbf{v} = 0$, we deduce that
\begin{equation}
\label{eq:translation}
F(\mathbf{x} + \lambda \mathbf{v}) = F(\mathbf{x}) \qquad \text{for all } \mathbf{x} \in \bR^3, \ \lambda \in \bR.
\end{equation}
In particular, $F(\mathbf{v}) = F(\mathbf{0}) = 0$. Since $a = F(1, 0, 0) \neq 0$ and $f$ has no rational root, $\mathbf{v}$ is therefore proportional neither to $(1, 0, 0)$ nor to any $(\tau^2, \tau, 1)$ with $\tau \in \bQ$, i.e.
\begin{equation}
\label{eq:vertexoff}
v_1^2 \neq v_0v_2.
\end{equation}
For each such $\mathbf{v}$, fix a basis $\mathbf{y}_1, \mathbf{y}_2$ of the lattice 
$$
\Lambda_{\mathbf{v}} = \{\mathbf{y} \in \bZ^3 : \mathbf{y} \cdot \mathbf{v} = 0\}
$$
so that 
\begin{equation}
\label{eq:reduced}
|\mathbf{y}_1| \leq |\mathbf{y}_2|, \quad 2|\mathbf{y}_1 \cdot \mathbf{y}_2| \leq |\mathbf{y}_1|^2, \quad |\mathbf{v}| \leq |\mathbf{y}_1| \cdot |\mathbf{y}_2| \leq \frac{2 \cdot |\mathbf{v}|}{\sqrt3}.
\end{equation} 
Indeed, in order to find such a basis, note that every positive definite binary quadratic form $ax^2 + bxy + cy^2$ is equivalent to a ``reduced form'' satisfying $|b| \leq a \leq c$. We apply this fact with the form $(x, y) \mapsto |x \mathbf{b}_1 + y \mathbf{b}_2|^2$ for any fixed basis $\mathbf{b}_1, \mathbf{b}_2$ of $\Lambda_{\mathbf{v}}$ and let $\mathbf{y}_1$, $\mathbf{y}_2$ be the resulting reduced basis. The first two inequalities follow immediately from the binary form $(x, y) \mapsto |x \mathbf{y}_1 + y \mathbf{y}_2|^2$ being reduced. For the last inequality, we need a lemma. 

\begin{lemma}
\label{ly1y2}
We have $\mathbf{y}_1 \times \mathbf{y}_2 = \pm \mathbf{v}$.
\end{lemma}

\begin{proof}
Since $\mathbf{v}$ is primitive, there is $\mathbf{y}_3 \in \bZ^3$ with $\mathbf{y}_3 \cdot \mathbf{v} = 1$. Every $\mathbf{u} \in \bZ^3$ can be written as
\[
\mathbf{u} = (\mathbf{u} \cdot \mathbf{v})\, \mathbf{y}_3 + \bigl(\mathbf{u} - (\mathbf{u} \cdot \mathbf{v})\,\mathbf{y}_3\bigr),
\]
where the second term lies in $\Lambda_{\mathbf{v}}$. Hence $\mathbf{y}_1, \mathbf{y}_2, \mathbf{y}_3$ span $\bZ^3$, so the matrix $U$ with rows $\mathbf{y}_1, \mathbf{y}_2, \mathbf{y}_3$ is unimodular.

Now observe that $\mathbf{y}_1 \times \mathbf{y}_2 = \lambda \mathbf{v}$ for some $\lambda \in \bR$. We have
$$
\pm 1 = \det(\mathbf{y}_3, \mathbf{y}_1, \mathbf{y}_2) = \mathbf{y}_3 \cdot (\mathbf{y}_1 \times \mathbf{y}_2) = \mathbf{y}_3 \cdot (\lambda \mathbf{v}) = \lambda,
$$
as desired.
\end{proof}

Returning to the proof of the last inequality in \eqref{eq:reduced}, it follows from Lemma \ref{ly1y2} and Lagrange's identity that
$$
|\mathbf{v}|^2 = |\mathbf{y}_1 \times \mathbf{y}_2|^2 = |\mathbf{y}_1|^2 |\mathbf{y}_2|^2 - (\mathbf{y}_1 \cdot \mathbf{y}_2)^2 \leq |\mathbf{y}_1|^2 |\mathbf{y}_2|^2,
$$
so we get $|\mathbf{v}| \leq |\mathbf{y}_1| \cdot |\mathbf{y}_2|$. Finally, the form $(x, y) \mapsto |x \mathbf{y}_1 + y \mathbf{y}_2|^2$ has discriminant $D = -4 |\mathbf{y}_1 \times \mathbf{y}_2|^2 = -4 |\mathbf{v}|^2$ again by Lagrange's identity, and hence $-D = 4ac - b^2 \geq 3ac$ proves the last inequality of \eqref{eq:reduced}.

Equation~\eqref{eq:translation} allows us to write $F$ in ``fewer variables'', as the next lemma makes precise.

\begin{lemma}
\label{lem:vertexform}
There are $A, B, C \in \bZ$ such that
\[
F(\mathbf{x}) = \Phi(\mathbf{y}_1 \cdot \mathbf{x}, \mathbf{y}_2 \cdot \mathbf{x}) \quad \textup{for all } \mathbf{x} \in \bR^3,\qquad \textup{ where } \Phi(s, t) := As^2 + Bst + Ct^2.
\]
Moreover, $AC\neq0$, $B^2 - 4AC \in \delta\,\bQ^{\times2}$, and $F$ is determined by $\mathbf{v}$ and $(A, B, C)$.
\end{lemma}

\begin{proof}
Since $\mathbf{v}$ is primitive, there is $\mathbf{y}_3 \in \bZ^3$ with $\mathbf{y}_3 \cdot \mathbf{v} = 1$. In Lemma \ref{ly1y2}, we proved that the matrix $U$ with rows $\mathbf{y}_1, \mathbf{y}_2, \mathbf{y}_3$ is unimodular.

Put $\mathbf{w} = U\mathbf{x}$ and $\tilde{F}(\mathbf{w}) = F(U^{-1} \mathbf{w})$. As $U^{-1}$ has integer entries, $\tilde{F}$ is a quadratic form with integer coefficients. Moreover, $U^{-1}$ maps $\mathbf{e}_3 = (0, 0, 1)$ to $\mathbf{v}$, so \eqref{eq:translation} becomes
\[
\tilde{F}(\mathbf{w} + \lambda \mathbf{e}_3) = F(U^{-1}(\mathbf{w} + \lambda \mathbf{e}_3)) = F(U^{-1}(\mathbf{w})) = \tilde{F}(\mathbf{w}) \qquad \text{for all } \mathbf{w} \in \bR^3, \ \lambda \in \bR.
\]
This readily implies that $\tilde{F}$ is a form in the variables $w_1$ and $w_2$ only. Write 
$$
\tilde{F}(\mathbf{w}) = \tilde{F}(w_1, w_2, 0) = Aw_1^2 + Bw_1w_2 + Cw_2^2
$$
for some $A, B, C \in \bZ$ and set $\Phi(s, t) = As^2 + Bst + Ct^2$. Then we have
\[
F(\mathbf{x}) = \tilde{F}(U(\mathbf{x})) = \tilde{F}(\mathbf{y}_1 \cdot \mathbf{x}, \mathbf{y}_2 \cdot \mathbf{x}, 0) = \Phi(\mathbf{y}_1 \cdot \mathbf{x}, \mathbf{y}_2 \cdot \mathbf{x}).
\]
But we also have $\Phi(s, t) = \tilde{F}(s, t, 0) = F\bigl(U^{-1}(s, t, 0)^{\mathrm T}\bigr)$. Thus each of $F$ and $\Phi$ arises from the other by a linear substitution, so they factor over the same fields. As $F$ does not factor over $\bQ$, neither does $\Phi$, so $AC\neq0$. As $F$ factors over $K$, so does $\Phi$; hence $B^2 - 4AC$ is a square in $K$ but not in $\bQ$, that is, $B^2 - 4AC \in \delta\,\bQ^{\times2}$. Finally, $\mathbf{y}_1$ and $\mathbf{y}_2$ depend only on $\mathbf{v}$, so $\mathbf{v}$ and $(A, B, C)$ determine $F$.
\end{proof}

To bound $A$, $B$ and $C$, view $\det(M_F) = 0$ as a cubic equation for $y$ with $x + y = c$ fixed. Lagrange's bound gives $|y| < 5H$, so $|x| < 6H$. Hence every coefficient of $F$ is less than $6H$ in absolute value, and $|F(\mathbf{x})| \leq 36H$ for $|\mathbf{x}| \leq 1$, and thus $|F(\mathbf{x}')| \leq 36H |\mathbf{x}'|^2$ for all $\mathbf{x}'$.

Define $\mathbf{u}_1 = \pm (\mathbf{y}_2 \times \mathbf{v})/|\mathbf{v}|^2$ and $\mathbf{u}_2 = \pm (\mathbf{y}_1 \times \mathbf{v})/|\mathbf{v}|^2$, where we choose the sign in such a way that
\begin{equation}
\label{euiOrtho}
\mathbf{u}_i \cdot \mathbf{y}_j = \delta_{ij};
\end{equation}
indeed, $\mathbf{u}_1 \cdot \mathbf{y}_2 = \mathbf{u}_2 \cdot \mathbf{y}_1 = 0$, and, moreover
$$
|\mathbf{u}_1 \cdot \mathbf{y}_1| = \frac{|(\mathbf{y}_2 \times \mathbf{v}) \cdot \mathbf{y}_1|}{|\mathbf{v}|^2} = \frac{|(\mathbf{y}_1 \times \mathbf{y}_2) \cdot \mathbf{v}|}{|\mathbf{v}|^2} = 1
$$
by Lemma~\ref{ly1y2}, and similarly for $\mathbf{u}_2 \cdot \mathbf{y}_2$. Since $\mathbf{y}_1, \mathbf{y}_2$ are orthogonal to $\mathbf{v}$, we deduce that
\begin{equation}
\label{euiLength}
|\mathbf{u}_1| = \frac{|\mathbf{y}_2|}{|\mathbf{v}|}, \qquad |\mathbf{u}_2| = \frac{|\mathbf{y}_1|}{|\mathbf{v}|}.
\end{equation}
We will now use \eqref{euiOrtho} and \eqref{euiLength} to bound $A, B, C$. 

First note that \eqref{euiOrtho} and Lemma~\ref{lem:vertexform} demonstrate that
$$
\Phi(s, t) = F(s \mathbf{u}_1 + t \mathbf{u}_2).
$$
We use this first with $(s, t) = (|\mathbf{y}_1|, 0)$ and $(s, t) = (0, |\mathbf{y}_2|)$. This yields the inequalities
$$
|A| \, |\mathbf{y}_1|^2 = |F(|\mathbf{y}_1| \mathbf{u}_1)| \leq 36H |\mathbf{y}_1|^2 |\mathbf{u}_1|^2 = 36H \frac{|\mathbf{y}_1|^2 \, |\mathbf{y}_2|^2}{|\mathbf{v}|^2} \leq 48H
$$
by \eqref{euiLength} and \eqref{eq:reduced}, and similarly $|C| \, |\mathbf{y}_2|^2 \leq 48H$. Finally, we have
$$
2Bst = \Phi(s, t) - \Phi(s, -t).
$$
We apply this with $s = |\mathbf{y}_1|$ and $t = |\mathbf{y}_2|$ to obtain
\begin{align*}
2|B| \, |\mathbf{y}_1| \, |\mathbf{y}_2| &\leq |\Phi(|\mathbf{y}_1|, |\mathbf{y}_2|)| + |\Phi(|\mathbf{y}_1|, -|\mathbf{y}_2|)| \\
&= |F(|\mathbf{y}_1| \, \mathbf{u}_1 + |\mathbf{y}_2| \mathbf{u}_2)| + |F(|\mathbf{y}_1| \, \mathbf{u}_1 - |\mathbf{y}_2| \mathbf{u}_2)| \\
&\leq 36H \left(\left||\mathbf{y}_1| \, \mathbf{u}_1 + |\mathbf{y}_2| \, \mathbf{u}_2\right|^2 + \left||\mathbf{y}_1| \, \mathbf{u}_1 - |\mathbf{y}_2| \, \mathbf{u}_2\right|^2\right) \\
&= 72H \left(|\mathbf{y}_1|^2 \, |\mathbf{u}_1|^2 + |\mathbf{y}_2|^2 \, |\mathbf{u}_2|^2\right) = \frac{144H |\mathbf{y}_1|^2 \, |\mathbf{y}_2|^2}{|\mathbf{v}|^2} \leq 192H,
\end{align*}
where we used the parallelogram law and \eqref{eq:reduced}.

Gathering the above bounds, we conclude that
\begin{equation}
\label{eq:ABCbox}
|A| \leq X_A := \frac{96H}{|\mathbf{y}_1|^2}, \qquad |B| \leq X_B := \frac{96H}{|\mathbf{y}_1|\,|\mathbf{y}_2|}, \qquad |C| \leq X_C := \frac{96H}{|\mathbf{y}_2|^2}.
\end{equation}
In particular, we have $|\mathbf{v}| \leq |\mathbf{y}_1|\,|\mathbf{y}_2| \leq |\mathbf{y}_2|^2 \leq 96H$, as $|C| \geq 1$. Henceforth we may thus assume that
\begin{equation}
\label{eq:ABCbasic}
X_A \geq X_B \geq X_C \geq 1.
\end{equation}

\subsection*{Imposing the Galois conditions}
Write $\mathrm{D}(\mathbf{v}) = v_1^2 - 4v_0v_2$. Then we can write $\mathrm{D}(s \mathbf{y}_1 + t \mathbf{y}_2) = \alpha s^2 + \beta st + \gamma t^2$ and we define
\[
\mathrm{R}(A, B, C) = (\alpha A - \gamma C)^2 + (\beta A + \gamma B) (\alpha B + \beta C).
\]
We claim that $\beta^2 - 4\alpha \gamma = 16(v_1^2 - v_0v_2)$; for later use, we already remark that the RHS is non-zero by \eqref{eq:vertexoff}. To prove this, write $\mathbf{y}_1 = (a_0, a_1, a_2)$ and $\mathbf{y}_2 = (b_0, b_1, b_2)$. Then we find $\alpha = a_1^2 - 4a_0a_2$, $\beta = 2a_1b_1 - 4(a_0b_2 + a_2b_0)$ and $\gamma = b_1^2 - 4b_0b_2$ and hence 
$$
\beta^2 - 4\alpha \gamma = 16(a_0b_2 - a_2b_0)^2 - 16(a_0b_1 - a_1b_0) (a_1b_2 - a_2b_1) = 16(v_1^2 - v_0v_2)
$$
by recalling that $\mathbf{y}_1 \times \mathbf{y}_2 = \pm \mathbf{v}$, see Lemma~\ref{ly1y2}.

The Gram matrix of the ternary quadratic form $\mathrm{R}$ has determinant $0$, and its principal $2 \times 2$ minors are $\frac{1}{4}(4\alpha \gamma - \beta^2) \alpha^2$, $\frac{1}{4}(4\alpha \gamma - \beta^2) \beta^2$ and $\frac{1}{4}(4\alpha \gamma - \beta^2) \gamma^2$ are not all zero (both $4\alpha \gamma - \beta^2$ and at least one of $\alpha, \beta$ or $\gamma$ are nonzero); so $\mathrm{R}$ has rank $2$.

Let $\theta$, $\theta'$ be the roots of $\Phi(s, 1)$, let $q_j(X) = \mathbf{y}_j \cdot (X^2, X, 1)$, and let $g = q_1 - \theta q_2$ and $g' = q_1 - \theta'q_2$, which are conjugate over $K$. Then $f = A\,gg'$. Hence
\[
\Delta(f) = A^6\,\mathrm{disc}(g)\,\mathrm{disc}(g')\,\mathrm{Res}(g, g')^2,
\]
where $\mathrm{Res}(g, g')\in\bQ^\times$, as it is invariant under Galois (and non-zero because $f$ is separable). Moreover, observe that $\mathrm{disc}(g) = \mathrm{D}(\mathbf{y}_1 - \theta \mathbf{y}_2) = \gamma \theta^2 - \beta \theta + \alpha$ and $\mathrm{disc}(g') = \mathrm{D}(\mathbf{y}_1 - \theta' \mathbf{y}_2) = \gamma \theta'^2 - \beta \theta' + \alpha$. Since $\mathrm{R}(A, B, C)$ is the homogeneous resultant of $As^2 + Bs + C = A (s - \theta) (s - \theta')$ and $\gamma s^2 - \beta s + \alpha$, we deduce that
$$
\Delta(f) = A^6\,\mathrm{disc}(g)\,\mathrm{disc}(g')\,\mathrm{Res}(g, g')^2 = A^4\,\mathrm{Res}(g, g')^2\,\mathrm{R}(A, B, C).
$$
If $G_f = V_4$, then $\Delta(f)$ is a square. If $G_f = C_4$, then we claim that $\delta\Delta(f)$ is a square. Indeed, we claim that the unique quadratic subfield of the splitting field contains both $K$ and $\sqrt{\Delta(f)}$. For $\sqrt{\Delta(f)}$, this follows from Galois theory. For $K$, note that not all ratios of coefficients of $g$ can be rational; otherwise, $g$ and $g'$ would be proportional, and the factorization $f = Agg'$ contradicts irreducibility of $f$. Hence one of the ratios must be in $K \setminus \bQ$, and it must also be in the splitting field, establishing the claim. So, in either case,
\begin{equation}
\label{eq:squarecond}
h(A,B,C)\ \text{is a non-zero square, for some } h\in\{\mathrm{R},\ (B^2-4AC)\,\mathrm{R}\}.
\end{equation}

\subsection*{The sieve}
Fix $\mathbf{v}$ and $C \neq 0$, and let $p$ be an odd prime with $p \nmid C (\beta^2 - 4\alpha \gamma) N$, where $N$ is one of $\alpha, \beta, \gamma$ that is non-zero. Then $\mathrm{R}$ has rank $2$ modulo $p$, so over $\overline{\bF_p}$ it is a product of two independent linear forms. Hence, using $p \nmid C$, we see that $\mathrm{R}(A, B, C)$, as a polynomial in $(A, B)$, is either equal to a product of two non-proportional affine-linear functions or equal to a non-constant affine linear function; in particular, $\mathrm{R}(A, B, C)$ is not equal to a constant times a square. As $B^2-4AC$ is irreducible of degree $2$ in $(A,B)$, the same holds for $(B^2 - 4AC) \mathrm{R}(A,B,C)$. Thus $z^2 = h(A,B,C)$ is absolutely irreducible over $\bF_p$ as a surface in $(A, B, z)$, and by the Lang--Weil estimate \cite[Chapter V, Theorem 5A]{Sch1976} it has $p^2 + O(p^{3/2})$ points. So $h(A, B, C)$ is a square modulo $p$ for at most $\frac{p^2}{2} + O(p^{3/2})$ pairs $(A, B) \bmod p$. 

\begin{proof}[Proof of Proposition~\ref{prop:V4C4}]
By Lemma~\ref{lem:vertexform} and the above, it suffices to count the pairs $(\mathbf{v}, (A, B, C))$ with $\mathbf{v}$ primitive, $|\mathbf{v}| \leq 96H$, $(A, B, C)$ satisfying \eqref{eq:ABCbox} and $AC \neq 0$, and \eqref{eq:squarecond}. For fixed $\mathbf{v}$ there are $\ll X_AX_BX_C \ll H^3/|\mathbf{v}|^3$ such $(A, B, C)$ thanks to \eqref{eq:ABCbasic}, and there are $O(R^3)$ primitive $\mathbf{v}$ with $R < |\mathbf{v}| \leq 2R$. Hence, choosing $W := \exp(\sqrt{\log H})$, the pairs with $|\mathbf{v}| > H/W$ contribute $O(H^3 \log W) = O(H^3 \sqrt{\log H})$.

Now let $|\mathbf{v}| \leq H/W$, so that $X_A \geq X_B \geq 48 \sqrt{3} W$, and fix $C$. As $C(\beta^2 - 4\alpha \gamma)N$ is a non-zero integer of absolute value bounded by $\ll H^4$, we may choose a set $E$ of $\lfloor(\log H)^{1/3}\rfloor$ primes in $((\log H)^2, 2(\log H)^2]$ that do not divide $2C(\beta^2 - 4 \alpha \gamma)N$. Then $M = \prod_{p \in E} p \leq W$ for large $H$. For each choice of $h$ in \eqref{eq:squarecond}, splitting $A$ and $B$ into residue classes modulo $M$ and applying the sieve bound above at each $p \in E$ shows that $h(A, B, C)$ is a square for at most
\[
\Bigl(\frac{2X_A}{M} + 1\Bigr) \Bigl(\frac{2X_B}{M} + 1\Bigr) \prod_{p\in E} \Bigl(\frac{p^2}{2} + O(p^{3/2})\Bigr) \ll X_AX_B\Bigl(\frac{1}{2}\Bigr)^{|E|}
\]
pairs $(A, B)$; here we recall that $X_A \geq X_B \geq 48 \sqrt{3} W \geq 48 \sqrt{3} M$ for large $H$ and thus 
$$
\frac{2X_A}{M} + 1\ \ll \frac{X_A}{M}, \qquad \frac{2X_B}{M} + 1 \ll \frac{X_B}{M}, \qquad \prod_{p \in E} \Bigl(1 + O(p^{-1/2})\Bigr) = O(1),
$$
where the last bound is a direct computation involving the choice of $E$. Summing over the two choices of $h$, there are at most $2X_C$ non-zero values of $C$, and $|\mathbf{v}| \leq H/W$, these pairs contribute
\[
\ll \Bigl(\frac{1}{2}\Bigr)^{(\log H)^{1/3}} \sum_{|\mathbf{v}| \leq H} \frac{H^3}{|\mathbf{v}|^3} \ll\Bigl(\frac{1}{2}\Bigr)^{(\log H)^{1/3}} H^3 \log H \ll H^3,
\]
as desired.
\end{proof}

\section{Degenerate decomposable ternary quadratic forms: Proof of Proposition~\ref{prop:degenerateforms}}
\label{sec:degenerate}

\begin{proof}[Proof of Proposition~\ref{prop:degenerateforms}]
Suppose $F(x_0, x_1, x_2) \in \hat{Y}^1(H) \setminus Y^1(H)$. Then $F$ is decomposable, but not over $\bQ$; we may write $F = rGH$ with $r \in \bQ^{\times}$ and the linear factors $G = a_0 x_0 + a_1 x_1 + a_2 x_2$ and $H = b_0 x_0 + b_1 x_1 + b_2 x_2$ Galois conjugates. Since $ra_0 b_0 = a_{00} = 0$, and $a_0$ and $b_0$ are Galois conjugates, we find that $a_0 = b_0 = 0$. Therefore $F$ is of the form
$$
F = a_{11}x_1^2 + a_{12} x_1 x_2 + a_{22} x_2^2
$$
with $|a_{11}|, |a_{12}|, |a_{22}| \leq H$, and there are $O(H^3)$ many such $F$.
\end{proof} 

\begin{remark}
\label{rBhargava}
Our ternary quadratic forms are related to the symmetric matrices that appear when counting fields (see Theorem 6.1 of \cite {ASVW}). In particular, as described in \cite{ASVW, Bha2005, Wood}, certain orbits of pairs of ternary quadratic forms $(A,B)$ are in correspondence with $D_4$ fields via pairs $(Q,R)$, where $Q$ is a quartic ring and $R$ is its cubic resolvent ring.  The binary cubic form associated with the resolvent ring $R$ is $4\det(Ax-By)$, which specialises to our $R_f(x)$ for suitable choices of $A$ and $B$.

In Bhargava's work \cite{Bha2005}, pairs $(A,B)$ with $a_{11} = b_{11} = 0$ (in their notation) correspond to reducible rings (not fields).  Since the factors of our $F$ are Galois conjugates over a quadratic extension field, once $a_{00} = 0$, these factors are independent of $x_0$ and have degree at most 2.  This is not surprising since those polynomials with cubic factors correspond to $G_f \subseteq S_3$, not those contained in $D_4$. In general, polynomials with $a_{00} = 0$ can further degenerate in several ways, including:
\begin{enumerate}
 \item (only constant term) $a_{11} = 0$, meaning $F = a_{22}x_2^2$ and $f = a_{22}$
 \item (no linear or constant term) $a_{22} = 0$, meaning $F = a_{11}x_1^2$ and $f = a_{11}X^2$
 \item (completely degenerate) $a_{11} = a_{22} = 0$, meaning $F = f = 0$,
\end{enumerate}
 although none of these are actually contained in $\hat{Y}^1(H)$ since they decompose over $\mathbb{Q}$.
The final case here is similar to the nilpotent ``deep cusp" of the field counting.  There are likely many more connections between the tools developed for field and polynomial counts that could be explored.
\end{remark}

\section{Decomposable ternary quadratic forms: Proof of Proposition~\ref{prop:decomposableforms}}
\label{Decomp}
We start by partitioning 
\begin{equation}
\label{eq:Y1 partition}
\hat{Y}^1(H) = \hat{Y}^+(H) \cup \hat{Y}^-(H),
\end{equation}
where $\hat{Y}^+(H)$ (respectively $\hat{Y}^-(H)$) contains all $F = \sum_{0 \leq i \leq j \leq 2} a_{ij} x_i x_j \in \hat{Y}^1(H)$ that decompose over a real (respectively imaginary) quadratic field. The proof of Proposition~\ref{prop:decomposableforms} relies entirely on Schmidt's work in \cite{Sch1995c}, where the cardinalities of sets comparable to $\hat{Y}^+(H)$ and $\hat{Y}^-(H)$ are established separately. Here, we only have to demonstrate that his machinery applies just as well in our skewed box.

We mostly follow Schmidt's notation. Recall that, up to a multiplicative constant, the form $F$ factors into Galois conjugate linear forms; we write $F = rGH$ as in \eqref{eq:F factors}. From here on, we fix one Archimedean absolute value $|\cdot|$ for each real quadratic number field $K$. We will also use the notation \mbox{$\alpha = (\alpha_0, \alpha_1, \alpha_2)$} and $||\alpha||_{\infty} = \max |\alpha_j|$, and similarly for $\alpha'$. More generally, for a tuple of complex numbers $\beta = (\beta_0, \beta_1, \beta_2)$, we denote $||\beta||_{\infty} = \max |\beta_j|$. The coefficients $a_{kj}$ of $F/r$ are related to those of $G$ and $H$ through the equalities
\begin{equation*}
a_{kj} = 
\begin{cases}
\alpha_k \alpha_k', & \text{if } k=j, \\
\alpha_k \alpha_j' + \alpha_j \alpha_k', & \text{if } k \neq j.
\end{cases}
\end{equation*}

We now state various definitions taken directly from Schmidt \cite{Sch1995c}.

\begin{defn}
A set $\mathcal{S} \subseteq \bR^6$ is of class $m$ if every line intersects $\mathcal{S}$ in the union of at most $m$ intervals and single points, and if the same is true of the projections of $\mathcal{S}$ onto any linear subspace.
\end{defn}

\begin{defn}
\label{def:posneg}
Let $\mathcal{S} \subseteq \bR^6$ be a closed set, containing the origin in its interior. 
We say $\mathcal{S}$ is of \emph{negative type} if the set $\mathcal{S}$
\begin{enumerate}
 \item[(N1)] is contained in the unit ball centred at the origin;
 \item[(N2)] is of class bounded by an absolute constant; 
 \item[(N3)] satisfies $(t \cdot T(v_1), t \cdot T(v_2), t \cdot T(v_3)) \in \mathcal{S}$ for all $(v_1,v_2,v_3) \in \mathcal{S}$ with $v_j \in \bR^2$, all orthogonal transformations $T$ of $\bR^2$, and all scalars $t \in [0,1]$.
\end{enumerate}
We say $\mathcal{S}$ is of \emph{positive type} if the set $\mathcal{S}$
\begin{enumerate}
 \item[(P1)] is contained in the set $\{(\beta, \gamma) \in \bR^6 : ||\beta||_{\infty} ||\gamma||_{\infty} \leq 2\}$;  
 \item[(P2)] satisfies $(t\beta, t'\gamma)\in \mathcal{S}$ for any $(\beta, \gamma) \in \mathcal{S}$ and $t, t' \in \bR$ with $|tt'| \leq 1$;
 \item[(P3)] satisfies for any $x > 1$ that the set \[ \mathcal{S}(x) := \mathcal{S} \cap \{(\beta, \gamma) \in \bR^6 : x^{-1} < ||\beta||_{\infty}/||\gamma||_{\infty} \leq 1 \} \] has closure of class bounded by an absolute constant.
\end{enumerate}
\end{defn}
For a set $\mathcal{S}^+$ of positive type, we will also denote
\begin{equation*}
\widetilde{\mathcal{S}}^+ := \mathcal{S}^+(\mathrm{e}),
\end{equation*}
where $\mathrm{e}$ is Euler's number. Furthermore, for $\mathcal{S} \subset \bR^6$, we denote by $\Vol(S)$ its standard Lebesgue volume (whenever it is defined).

\begin{remark}
\label{rem:Schmidt1}
For clarity, we have chosen to use Schmidt's original conditions (N1) and (P1). However, the constants $1$ and $2$ in these definitions are not important (and Schmidt's $\mathcal{S}^-$ in fact fails the former); rather, these must be bounded by absolute constants for Schmidt's proof to work. 
\end{remark}

\begin{defn}
\label{def:HSP}
Let $K/\bQ$ be a quadratic field with Galois involution $\sigma$. Given a tuple $(\alpha_0, \alpha_1, \alpha_2) \in K^3$, let $\mathfrak{a}$ be the ideal generated by the $\alpha_j$. Denote by $N(\mathfrak{a})$ the norm of this ideal. Furthermore, set $\alpha = (\alpha_0, \alpha_1, \alpha_2)$ and write 
$$
\hat{\alpha} := 
\begin{cases} 
(\alpha_0, \alpha_1, \alpha_2, \sigma(\alpha_0), \sigma(\alpha_1), \sigma(\alpha_2)) &\text{if } K \text{ is real quadratic}, \\
(\Re(\alpha_0), \Im(\alpha_0), \Re(\alpha_1), \Im(\alpha_1), \Re(\alpha_2), \Im(\alpha_2)) &\text{if } K \text{ is imaginary quadratic}.
\end{cases}
$$
Given a set $\mathcal{S} \subseteq \bR^6$ of positive or negative type, we define 
\begin{equation*}
H_{\infty}^{\mathcal{S}}(\alpha) := \min_{t>0}\{t: t^{-1}\hat{\alpha} \in \mathcal{S} \}.
\end{equation*}
Lastly, if $P = (\alpha_0 : \alpha_1 : \alpha_2) \in \bP^2(K)$, we define its $\mathcal{S}$-height
\begin{equation*}
H^{\mathcal{S}}(P) := H^{\mathcal{S}}(\alpha) := \frac{H_{\infty}^{\mathcal{S}}(\alpha)^2}{N(\mathfrak{a})}.
\end{equation*}
\end{defn}
One may check that $H^{\mathcal{S}}(P)$ does not depend on the chosen representative of $\alpha$.

\begin{defn}
Given a point $P = (\alpha_0 : \alpha_1 : \alpha_2) \in \bP^2(\overline{\bQ})$, define $\bQ(P)$ as the extension of $\bQ$ obtained by adjoining all ratios $\alpha_i/\alpha_j$ with $\alpha_j \neq 0$.
\end{defn}

The following result of Schmidt \cite[Theorem~3a]{Sch1995c} is key.

\begin{lemma}
\label{lem:ZH}
If $\mathcal{S}^+$ is a set of positive type, then the number $Z^+(H)$ of points $P \in \bP^2(\overline{\bQ})$ with $\bQ(P)$ real quadratic and $H^{\mathcal{S}^+}(P) \leq H$ is
\begin{equation*}
Z^+(H) = \frac{\Vol(\widetilde{\mathcal{S}}^+)}{2\zeta(3)^2} H^3 \log{H} + O(H^3 \sqrt{\log{H}}).
\end{equation*}

Similarly, if $\mathcal{S}^-$ is a set of negative type, then the number $Z^-(H)$ of points $P \in \bP^2(\overline{\bQ})$ with $\bQ(P)$ imaginary quadratic and $H^{\mathcal{S}^-}(P) \leq H$ is
\begin{equation*}
Z^-(H) = \frac{4\Vol(\mathcal{S}^-)}{\pi \zeta(3)^2}H^3 \log{H} + O(H^3 \sqrt{\log{H}}).
\end{equation*}
\end{lemma}

We are now ready for the proof of Proposition~\ref{prop:decomposableforms}. We split it in two parts: first, we define the sets $\mathcal{S}^+$ and $\mathcal{S}^-$ needed in our application, and show they are of positive and negative type, respectively, by verifying the conditions in Definition~\ref{def:posneg}. We then finish the argument by connecting the height $H^{\mathcal{S}}(P)$ to our height, as in \cite{Sch1995c}.

\begin{defn}
\label{def:S+S-}
Let $A>0$ be a constant. Define $\mathcal{S}_A^{-}$ as the set of $(\xi_0, \eta_0, \xi_1, \eta_1, \xi_2, \eta_2) \in \bR^6$ given by
\begin{align}
\xi_k^2 + \eta_k^2 &\leq A \quad \textup{ for } k \in \{0, 2\}, \label{eq:S-1} \\
2|\xi_k \xi_j + \eta_k \eta_j| &\leq A \quad \textup{ for } (k, j) \in \{(0, 1), (1, 2)\}, \label{eq:S-2} \\
|2\xi_0 \xi_2 + 2\eta_0 \eta_2 + \xi_1^2 + \eta_1^2| &\leq A. \label{eq:S-3}
\end{align}
Furthermore, define $\mathcal{S}_A^{+}$ as the set of $(\beta_0, \beta_1, \beta_2, \gamma_0, \gamma_1, \gamma_2) \in \bR^6$ satisfying the inequalities
\begin{align}
|\beta_k \gamma_k| &\leq A \quad \textup{ for } k \in \{0, 2\}, \label{eq:S+1} \\
|\beta_k \gamma_j + \beta_j \gamma_k| &\leq A \quad \textup{ for } (k, j) \in \{(0, 1), (1, 2)\}, \label{eq:S+2} \\
|\beta_0 \gamma_2 + \beta_2 \gamma_0 + \beta_1 \gamma_1| &\leq A. \label{eq:S+3}
\end{align}
\end{defn}

\begin{lemma}
\label{lem:S+S-}
Fix $A = 1/10$. Then $\mathcal{S}^- := \mathcal{S}_A^-$ is of negative type and $\mathcal{S}^+ := \mathcal{S}_A^+$ is of positive type.
\end{lemma}

\begin{remark}
Continuing the discussion of Remark~\ref{rem:Schmidt1}, we note that the properties (N2), (N3), (P2) and (P3) of Definition~\ref{def:posneg} are invariant under the choice of $A$, but the properties (N1) and (P1) are not. This necessitates an explicit choice of $A$, even if a small alteration in Schmidt's setup would allow $A$ to be any positive constant without affecting the results. Here we have chosen to stay close to Schmidt's text.
\end{remark}

\begin{proof}
We first treat $\mathcal{S}^-$. Certainly $\mathcal{S}^-$ is closed, contains the origin in its interior, and is contained in the unit ball centered at the origin.

We will now show that $\mathcal{S}^-$ is of bounded class. By definition, the set $\mathcal{S}^-$ is semi-algebraic. It follows from the Tarski--Seidenberg theorem that any projection of $\mathcal{S}^-$ is also semi-algebraic and moreover, by the effective version of Tarski--Seidenberg \cite[Theorem 14.16]{RAG}, there is an absolute constant $C$ such that its projection can be defined by at most $C$ equations of degree each also bounded by $C$; here the essential point is that $C$ does not depend on the projection. By parametrising a line in the usual way, we can write the intersection of a line with any semi-algebraic set as a new semi-algebraic set given by the same number of equations and a degree bound depending only on the degrees of the initial semi-algebraic set. From these two facts and using that a semi-algebraic set in $\mathbb{R}$ is a union of points and intervals, we conclude that $\mathcal{S}^-$ must be of bounded class.

It remains to check condition (N3). Certainly $tv \in \mathcal{S}^-$ for any $v \in \mathcal{S}^-$ and $t \in [0,1]$. Now, fix an orthogonal transformation
\begin{equation*}
T = \begin{pmatrix}
 \cos{\theta} & \pm \sin{\theta} \\
 \sin{\theta} & \mp \cos{\theta}
\end{pmatrix}
\end{equation*}
of $\bR^2$. One may check that when $T$ acts on each of the pairs $(\xi_k, \eta_k)$, the resulting pairs satisfy the same inequalities \eqref{eq:S-1}, \eqref{eq:S-2}, and \eqref{eq:S-3}. 

Next, we show that $\mathcal{S}^+$ is of positive type. Clearly $\mathcal{S}^+$ is closed and contains the origin in its interior. Write $\beta = (\beta_0, \beta_1, \beta_2)$ and $\gamma = (\gamma_0, \gamma_1, \gamma_2)$. Condition (P2) is immediate, and for (P3) one may use the same argument as for case (N2).
It remains to show that condition (P1) holds. First, observe that the matrix $\beta \gamma^T$ has rank bounded by $1$. By sub-additivity of the rank, the symmetric matrix 
\[
M_{\beta, \gamma} := \beta \gamma^T + \gamma \beta^T = (\beta_k \gamma_j + \beta_j \gamma_k)_{0\leq j,k \leq 2}
\]
has rank at most $2$. Observe that $M_{\beta,\gamma}$ has the form
\begin{equation*}
M_b := \begin{pmatrix}
 2b_{00} & b_{01} & s-b_{11} \\
 b_{01} & 2b_{11} & b_{12} \\
 s-b_{11} & b_{12} & 2b_{22}
\end{pmatrix},
\end{equation*}
with $|b_{00}|, |b_{22}|, |b_{01}|, |b_{12}|, |s| \leq 1/10$; indeed, take 
$$
b_{jk} = 
\begin{cases} 
\beta_j \gamma_k + \beta_k \gamma_j &\text{if } j \neq k, \\
\beta_j \gamma_k &\text{if } j = k,
\end{cases}
\quad \quad \text{ and } \quad \quad s = \beta_1 \gamma_1 + \beta_0 \gamma_2 + \beta_2 \gamma_0. 
$$
The condition that $\det(M_b) = 0$ is equivalent to
\begin{equation*}
b_{11}^3 - 2 s b_{11}^2 + 
 (b_{01} b_{12} - 4 b_{00} b_{22} + s^2) b_{11} + (b_{01}^2 b_{22} - b_{01}b_{12} s + b_{00} b_{12}^2) = 0.
\end{equation*}
The coefficients of this cubic are bounded in absolute value by $2/10$, $6/100$, and $3/1000$, respectively. By Lagrange's inequality for the absolute value of the roots of a polynomial in terms of its coefficients, we obtain that $|b_{11}| \leq 2 \max \{2/10,\, 6^{1/2}/10, \, 3^{1/3}/10\} < 1/2$. In particular, for the matrix $M_{\beta, \gamma}$ we obtain $|\beta_{1} \gamma_{1}| \leq 1/2$, hence $|\beta_0 \gamma_2 + \beta_2 \gamma_0| \leq 1$. Therefore $|\beta_k \gamma_j + \beta_j \gamma_k| \leq 1$ and $|\beta_j| \leq 1/(2|\gamma_j|)$ and $|\gamma_j| \leq 1/(2|\beta_j|)$ for all $j$ and $k$. Now suppose $||\beta||_{\infty} = |\beta_k| \neq 0$ and $||\gamma||_{\infty} = |\gamma_j| \neq 0$. If $j=k$ then $|\beta_k||\gamma_j| \leq 1/2$ and we are done. If not, then 
\begin{equation*}
||\beta||_{\infty} ||\gamma||_{\infty} = |\beta_k \gamma_j| \leq |\beta_k \gamma_j + \beta_j \gamma_k| + |\beta_j \gamma_k| \leq 1 + \frac{1}{4|\beta_k \gamma_j|} = 1 + \frac{1}{4||\beta||_{\infty} ||\gamma||_{\infty}}.
\end{equation*}
Therefore
\begin{equation*}
||\beta||_{\infty} ||\gamma||_{\infty} \leq \frac{1 + \sqrt{1 + 1}}{2} < 2,
\end{equation*}
as was to be shown.
\end{proof}

We are now ready to finish the proof of Proposition~\ref{prop:decomposableforms}.

\begin{proof}[Proof of Proposition~\ref{prop:decomposableforms}]
We essentially repeat Schmidt's proof in \cite{Sch1995c}, given on the first page of the proof of Theorem 4a therein, supplying first some additional context and details. 

Let $F = \sum_{0 \leq i \leq j \leq 2} a_{ij} x_i x_j \in \bQ[x_0, x_1, x_2]$ be a ternary quadratic form. Denote by $\sim$ the equivalence relation on the set of such forms given by $F_1 \sim F_2$ if there exists $c \in \bQ^{\times}$ such that $F_1 = cF_2$. Fix a quadratic extension $K/\bQ$ and denote by $\sigma$ the non-trivial element of its Galois group. Given $P = (\alpha_0, \alpha_1, \alpha_2) \in K^3$, define the linear form $G_P = \sum_{j = 0}^2 \alpha_j x_j$. Consider the map
$$
\phi_K \colon \Big\{P \in \bP^2(K) : P \neq \sigma(P)\Big\} \longrightarrow \left\{\begin{array}{c}\textup{ternary quadratic } \\ \textup{forms that decompose over }  \\ K \textup{ but not over } \bQ \end{array} \right\}\Big{/}\!\!\sim 
$$
obtained by sending $P$ to $G_P G_{\sigma(P)}$. Then $\phi_K$ is well-defined, two-to-one and surjective. Indeed, $\phi_K$ is clearly well-defined. Moreover, we have $\phi_K(P) = \phi_K(\sigma(P))$, and if $Q \not \in \{P, \sigma(P)\}$, then $\phi_K(Q) \neq \phi_K(P)$ by uniqueness of factorisation. For surjectivity, given such a decomposable form $F$, there exists a constant $r \in \bQ^{\times}$ and a linear form $G = \alpha_0 x_0 + \alpha_1 x_1 + \alpha_2 x_2$ such that $F = rG \sigma(G)$. Then writing $P = (\alpha_0 : \alpha_1 : \alpha_2)$, we get $\phi_K(P) \sim F$.

Define the height of $F$ as
\begin{equation*}
H(F) := \max\{ |a_{00}|, |a_{22}|, |a_{01}|, |a_{12}|, |a_{02} + a_{11}| \} \prod_p \max_{i, j}(|a_{ij}|_p).
\end{equation*}
This is a projective height in the sense that $H(F) = H(\lambda F)$ for all $\lambda \in \bQ^\times$.

Recall the definitions of $\mathcal{S}_A^+$ and $\mathcal{S}_A^-$ from Definition~\ref{def:S+S-}, and the fixed choices $A = 1/10$ and $\mathcal{S}^+ := \mathcal{S}_{1/10}^+$ and $\mathcal{S}^- := \mathcal{S}_{1/10}^-$ from Lemma~\ref{lem:S+S-}; the latter two sets were there shown to be sets of positive, respectively negative, type. Take $\mathcal{S} \in \{\mathcal{S}^+, \mathcal{S}^-\}$, depending on the signature of $K$. Recall the $\mathcal{S}$-height defined in Definition~\ref{def:HSP}. We claim that $\phi_K$ respects the height, in the sense that 
\begin{equation}
\label{eq:height-equality}
H(\phi_K(P)) = A H^{\mathcal{S}}(P).
\end{equation}

\emph{Proof of \eqref{eq:height-equality}.} Fix representatives $\alpha_0, \alpha_1, \alpha_2$ of the coordinates of $P$ and let $\mathfrak{a}$ be the ideal generated by these elements. By Gauss's lemma, the ideal $\mathfrak{a} \mathfrak{\sigma(a)}$ equals the ideal generated by the coefficients of $G_P G_{\sigma(P)}$. The unique positive, rational generator of this ideal is $\prod_p \max_{i, j}(|a_{ij}|_p)^{-1}$, and hence it suffices to show that 
\begin{equation}
\label{eq:Hinftymax}
\max\{ |a_{00}|, |a_{22}|, |a_{01}|, |a_{12}|, |a_{02} + a_{11}| \} = A H^{\mathcal{S}}_{\infty}(\alpha)^2.
\end{equation}
For this, note that the quantity $M$ on the left-hand side of \eqref{eq:Hinftymax} is the maximum of
\begin{alignat*}{2}
& |\alpha_k \alpha_k'| 
\qquad \qquad &&(k \in \{0, 2\}), \\
& |\alpha_k \alpha_j' + \alpha_j \alpha_k'| \qquad &&((k,j) \in \{(0, 1), (1, 2)\}), \\
& |\alpha_0 \alpha_2' + \alpha_2 \alpha_0'+ \alpha_1\alpha_1'|. \qquad &&
\end{alignat*}
On the other hand, the quantity
\[
H^{\mathcal{S}}_{\infty}(\alpha) = \min_{t>0}\{t: t^{-1}\hat{\alpha} \in \mathcal{S}\}
\]
appearing on the right-hand side of \eqref{eq:Hinftymax} is, for $\mathcal{S} = \mathcal{S}^+$, the least $t$ such that
\begin{align*}
t^{-2}|\alpha_k \alpha_k'| &\leq A \qquad (k \in \{0, 2\}), \\
t^{-2}|\alpha_k \alpha_j' + \alpha_j \alpha_k'| &\leq A \qquad ((k, j) \in \{(0, 1), (1, 2)\}), \\
t^{-2}|\alpha_0 \alpha_2' + \alpha_2 \alpha_0' + \alpha_1 \alpha_1'| &\leq A.
\end{align*}
So $H^{\mathcal{S}}_{\infty}(\alpha) = \sqrt{A^{-1} M}$. For $\mathcal{S}^-$, where we recall that $\alpha_k = \xi_k + \eta_k i$ for each $k$, a similar argument yields the same result. This finishes the proof of \eqref{eq:Hinftymax} and hence of the claim \eqref{eq:height-equality}.

\bigskip

We now complete the proof of the proposition. Define $\hat{\mathcal{Y}}^{\pm}(H)$ as the number of integral ternary quadratic forms $F$, up to scaling, that decompose over a quadratic field $K$ of signature $\pm$ but not over $\bQ$, and with height $H(F)$ bounded by $H$. Recall the definitions of $Z^{\pm}(H)$ from Lemma~\ref{lem:ZH}. Using the height equality \eqref{eq:height-equality} and that $\phi_K$ is two-to-one, we deduce that 
\begin{equation}
\label{eq:YpmZpm}
\hat{\mathcal{Y}}^{\pm}(H) = \frac{1}{2} Z^{\pm}(H/A).
\end{equation}
The projective and standard counting functions $\hat{\mathcal{Y}}^{\pm}(H)$ and $\hat{Y}^{\pm}(H)$ (see \eqref{eq:Y1 partition}) are related through $\hat{Y}^{\pm}(H) = 2\sum_{t \ge 1} \hat{\mathcal{Y}}^{\pm}(H/t)$, since $\hat{\mathcal{Y}}^{\pm}(H)$ count $F$ and $-F$ together, but $\hat{Y}^{\pm}(H)$ count $F$ and $-F$ separately. Furthermore, we may truncate the sum at $t=H$ because any primitive integral form $F$ with $H(F)=0$ must be a multiple of $x_0x_2-x_1^2$, which is not decomposable. Thus Lemma~\ref{lem:ZH} and \eqref{eq:YpmZpm} imply
\begin{align*}
\# \hat{Y}^{+}(H) &= 2 \cdot \frac{1}{2} \cdot \frac{\Vol(\widetilde{\mathcal{S}}_A^+)}{2\zeta(3)^2} \sum_{t=1}^H \left(\frac{H}{At}\right)^3 \log\left(\frac{H}{At}\right) + O\left( \sum_{t=1}^H \left(\frac{H}{At}\right)^3 \sqrt{\log\left(\frac{H}{At}\right)} \right) \\
&= \frac{\Vol(\widetilde{\mathcal{S}}_A^+)}{2\zeta(3) A^3} H^3 \log{H} + O(H^3 \sqrt{\log{H}}).
\end{align*}
A similar argument gives
\begin{equation*}
\# \hat{Y}^{-}(H) = \frac{4\Vol(\mathcal{S}_A^-)}{\pi \zeta(3) A^3} H^3 \log{H} + O(H^3 \sqrt{\log{H}}).
\end{equation*}
Since $\Vol(\mathcal{S}_A^-)/A^3 = \Vol(\mathcal{S}_1^-)$ and $\Vol(\widetilde{\mathcal{S}}_A^+)/A^3 = \Vol(\widetilde{\mathcal{S}}_1^+)$, using \eqref{eq:Y1 partition} finishes the proof of the proposition. Explicitly, the volumes are
\begin{equation}
\label{eq:V-}
\Vol(\mathcal{S}_1^-) = \int_{\bR^6} \boldsymbol{1}_{\eqref{eq:S-1}, \eqref{eq:S-2}, \eqref{eq:S-3} \textup{ with } A = 1} \d \xi_0 \d \xi_1 \d \xi_2 \d \eta_0 \d \eta_1 \d \eta_2
\end{equation}
and
\begin{align}
\label{eq:V+}
\Vol(\widetilde{\mathcal{S}}_1^+) = \int_{\bR^6} \boldsymbol{1}_{\eqref{eq:S+1},\eqref{eq:S+2}, \eqref{eq:S+3} \textup{ with } A=1, \textup{ and } \mathrm{e}^{-1} < \frac{||\beta||_\infty}{||\gamma||_\infty} \leq 1} \d \beta_0 \d \beta_1 \d \beta_2 \d \gamma_0 \d \gamma_1 \d \gamma_2. 
\end{align}
\end{proof}

\section{\texorpdfstring{Reducible $V_4$ quartics: Proof of Theorem~\ref{thm:V4-intransitive}}{Reducible V4 quartics: Proof of Theorem~\ref{thm:V4-intransitive}}}
\label{sec:V4-intransitive}

	The goal of this section is to prove Theorem~\ref{thm:V4-intransitive}. We proceed in very similar fashion as before.
	
	\begin{lemma}
		\label{lem:reducible V4}
		We have $\# Y^0(H) = N_{2 \, 2, V_4}(H) + O(H^3)$.
	\end{lemma}
	\begin{proof}
		Consider the expression for $\# Y^0(H)$ in Proposition~\ref{prop:Y0HY1H}. The counts $N_{2^2, C_2}$ and $N_{2\, 2, C_2}$ are handled by Lemmas~\ref{lem:C2bound} and \ref{squarequad}. All remaining polynomials counted by $\# Y^0(H)$ but not by $N_{2 \, 2, V_4}(H)$ have at least two (not-necessarily distinct) linear factors, and are thus counted in Lemma~\ref{lem:Dubickas}.
	\end{proof}
	
Consider tuples $\alpha = (\alpha_0, \alpha_1, \alpha_2) \in \bR^3$ and $\alpha'= (\alpha_0', \alpha_1', \alpha_2') \in \bR^3$. The proof of Theorem~\ref{thm:V4-intransitive}, which again follows Schmidt (see \cite[p.~366-368]{Sch1995c}), utilises the function $W\colon \bR^3 \times \bR^3 \to \bR$ given by
$$
	W(\alpha, \alpha') = \max \{ |\alpha_0 \alpha_0'|, |\alpha_2 \alpha_2'|, |\alpha_0 \alpha_1' + \alpha_1 \alpha_0'|, |\alpha_1 \alpha_2' + \alpha_2 \alpha_1'|, |\alpha_1 \alpha_1' + \alpha_0 \alpha_2' + \alpha_2 \alpha_0'| \};
$$
this is the analogue of Schmidt's $G$. Note that the region in $\bR^6$ defined by $W(\alpha, \alpha') \leq A$ is simply the set $\mathcal{S}_A^+$.

We will employ the following result at various points in this section.
\begin{lemma}
	\label{lem:Gelfond}
	There are absolute constants $C > c > 0$ such that
	\begin{equation}
		\label{eSchmidtSqueeze}
		c ||\alpha||_{\infty} ||\alpha'||_{\infty} \leq W(\alpha, \alpha') \leq C ||\alpha||_{\infty} ||\alpha'||_{\infty}.
	\end{equation}
\end{lemma}
\begin{proof}
	With the notation $g_{\alpha}(X) = \alpha_0 X^2 + \alpha_1 X + \alpha_2$ and $g_{\alpha'}(x) = \alpha_0' X^2 + \alpha_1' X + \alpha_2' \in \bR[X]$, we note that $W(\alpha, \alpha') = ||g_{\alpha}g_{\alpha'}||_{\infty}$. Gelfond's lemma \cite[Lemma~1.6.11]{BG} implies $c ||g_{\alpha}||_{\infty} ||g_{\alpha'}||_{\infty} \leq ||g_{\alpha}g_{\alpha'}||_{\infty} \leq C ||g_{\alpha}||_{\infty} ||g_{\alpha'}||_{\infty}$ for absolute constants $C>c>0$. This is the same statement as \eqref{eSchmidtSqueeze}.
\end{proof}
	
 Defining $\hat{Y}^0(H)$ entirely analogously to $\hat{Y}^1(H)$ (see \eqref{eq:hatY1H}), we obtain the following analogue of Proposition~\ref{prop:degenerateforms}: 
\begin{prop}
\label{prop:Qdegenerateforms}
We have $\# \hat{Y}^0(H) = \# Y^0(H) + O(H^3)$.
\end{prop}

\begin{proof}
Suppose $F(x_0, x_1, x_2) \in \hat{Y}^0(H) \setminus Y^0(H)$. 
Then $F$ is decomposable over $\bQ$; we may write $F = rGG'$ with $r \in \bZ$ and linear factors $G = \alpha_1 x_1 + \alpha_2 x_2, \, G' = \alpha_0' x_0 + \alpha_1' x_1 + \alpha_2' x_2 \in \bZ[x_0, x_1, x_2]$ each with content $1$, where we have assumed without loss of generality that the coefficient of $x_0$ in $G$ vanishes. 
Let $\alpha$ and $\alpha'$ denote the corresponding integer vectors. Since $F \in \hat{Y}^0(H)$, we have $|r| W(\alpha, \alpha') \leq H$, so by Lemma~\ref{lem:Gelfond} and the fact that $\alpha$ and $\alpha'$ are nonzero integer vectors, we find that $|r|  \cdot ||\alpha ||_{\infty} ||\alpha'||_{\infty} = O(H)$.
In other words $|r| \cdot ||G||_{\infty} \cdot ||G'||_{\infty} \leq C'H$ for some absolute $C'$. Note that there are at most $O(m)$ many forms $G$ with $||G||_{\infty} = m$. Thus the number of tuples $(r,G,G')$ satisfying the above bound, and hence the cardinality of $\hat{Y}^0(H) \setminus Y^0(H)$, is bounded by
\begin{equation*}
\sum_{1 \leq |r|, m \leq C'H}  4m (C'H/(|r|m))^3 \ll H^3,
\end{equation*}
as desired.
\end{proof}
	
We are now ready to prove Theorem~\ref{thm:V4-intransitive}.
	
\begin{proof}[Proof of Theorem~\ref{thm:V4-intransitive}]
By Lemma~\ref{lem:reducible V4} and Proposition~\ref{prop:Qdegenerateforms} it suffices to show
\begin{equation*}
	\# \hat{Y}^0(H) = \frac{\Vol(\widetilde{\mathcal{S}}_1^+)}{2\zeta(3)} H^3 \log{H} + O(H^3).
\end{equation*}
As mentioned above, we again follow Schmidt, see \cite[p.~366-368]{Sch1995c}, often borrowing his notation for ease of comparison. Let $Z_{10}(H)$ be the number of (not-necessarily primitive) ordered pairs $(\alpha,\alpha')\in \bZ^3 \times \bZ^3$ with $||\alpha||_{\infty}, ||\alpha'||_{\infty} \geq 1$ and $W(\alpha, \alpha') \leq H$.  Let $Z_{10}'(H)$ be the same count, but restricted to those $(\alpha,\alpha')$ with $\alpha$ primitive. 
To any pair $(\alpha,\alpha')\in \bZ^3 \times \bZ^3$ we may associate the ternary quadratic form
\begin{equation*}
	F_{(\alpha, \alpha')} = (\alpha_0 x_0 + \alpha_1 x_1 + \alpha_2 x_2)(\alpha_0' x_0 + \alpha_1' x_1 + \alpha_2' x_2)
\end{equation*}
counted by $\hat{Y}^0(H)$.
Let $(\alpha, \alpha')$ and $(\gamma, \gamma')$ be two pairs counted by $Z_{10}'(H)$, so that in particular $\alpha$ and $\gamma$ are primitive, and suppose $F_{(\alpha, \alpha')} = F_{(\gamma, \gamma')}$. Denote the content of $\alpha'$ by $k$.
 By uniqueness of factorisation, the pair $(\gamma, \gamma')$ is among the four pairs $(\alpha, \alpha')$, $(-\alpha, -\alpha')$, $(\alpha'/k, k\alpha)$, $(-\alpha'/k, -k\alpha)$.
 On the other hand, these four pairs are distinct in all but $O(H^{3/2})$ cases: indeed, they are not distinct if and only if $\alpha' = \pm k \alpha$, in which case $||\alpha||_{\infty} \ll \sqrt{H/k}$ by Lemma~\ref{lem:Gelfond}, and there are only $O(H^{3/2})$ such tuples $(\alpha, k)$ and hence pairs $(\alpha, \alpha')$. In all other cases, the four aforementioned pairs are counted separately by $Z_{10}'(H)$. Combining these observations with M\"obius inversion for $Z_{10}'(H)$, we obtain
\begin{equation*}
	\# \hat{Y}^0(H) = \frac{1}{4} Z_{10}'(H) +  O(H^{3/2}) = \frac{1}{4} \sum_{d \ge 1} \mu(d) Z_{10}(H/d) + O(H^{3/2}).
\end{equation*}
Consequently, it suffices to show the asymptotic
\begin{equation}
	\label{eq:Z10Hasymp}
	Z_{10}(H) = 2 \Vol(\widetilde{\mathcal{S}}_1^+) H^3 \log{H} + O(H^3).
\end{equation}

Let $\mathcal{T} \subset \bR^6$ be the set of tuples $(\alpha, \alpha') \in \bR^3 \times \bR^3$ satisfying $W(\alpha, \alpha') \leq H$ and $||\alpha||_{\infty}, ||\alpha'||_{\infty} \ge 1$, so that $Z_{10}(H) = \# (\mathcal{T} \cap \bZ^6)$. Applying Davenport's lemma, the asymptotic \eqref{eq:Z10Hasymp} follows if we show that:
\begin{enumerate}
	\item[(D1)] We have
	$$
	\mathrm{Vol}(\mathcal{T}) = 2 \Vol(\widetilde{\mathcal{S}}_1^+) H^3 \log H + O(H^3);
	$$ \
	\item[(D2)] For all coordinate projections $\pi: \bR^6 \rightarrow \bR^m$ (with $m \leq 5$), we have 
	$$
	\mathrm{Vol}(\pi(\mathcal{T})) = O(H^3).
	$$ 
\end{enumerate}
We show (D1). Let $\alpha = r \beta$ and $\alpha' = r' \beta'$ with $||\beta||_\infty = ||\beta'||_\infty = 1$. To compute the volume of $\mathcal{T}$, we write $\mathcal{C}(2)$ for the set of $\beta \in \bR^3$ with $||\beta||_\infty = 1$. Writing $\mathrm{d}\beta$ for the associated volume element, we have $\mathrm{d}\alpha = r^2 \mathrm{d}r \, \mathrm{d} \beta$, and similarly for $\mathrm{d}\alpha'$. Hence we have
$$
\mathrm{Vol}(\mathcal{T}) = \int_{\mathcal{C}(2)} \mathrm{d}\beta \int_{\mathcal{C}(2)} \mathrm{d}\beta' \int_1^{H/W(\beta, \beta')} r^2 \mathrm{d}r \int_1^{H/(W(\beta, \beta') r)} (r')^2 \mathrm{d}r'.
$$
Evaluating the integrals with respect to $r$ and $r'$ yields
\begin{multline*}
	\mathrm{Vol}(\mathcal{T}) = \frac{H^3 \log{H}}{3} \int_{\mathcal{C}(2)} \int_{\mathcal{C}(2)} \frac{1}{W(\beta, \beta')^3} \mathrm{d}\beta \mathrm{d}\beta' \, + \\
	O\left(H^3 \int_{\mathcal{C}(2)} \int_{\mathcal{C}(2)} \frac{1+|\log(W(\beta, \beta'))|}{W(\beta, \beta')^3} \mathrm{d}\beta \mathrm{d}\beta'\right).
\end{multline*}
Note that the integrals above indeed converge by \eqref{eSchmidtSqueeze}, as $\frac{1}{W(\beta, \beta')^3}$ and $\frac{|\log(W(\beta, \beta'))|}{W(\beta, \beta')^3}$ are bounded on $\mathcal{C}(2) \times \mathcal{C}(2)$ by Lemma~\ref{lem:Gelfond}, so the error term in the last line is $O(H^3)$. It remains to show
\begin{equation}
	\label{eq:VolTVolS1}
	\int_{\mathcal{C}(2)} \int_{\mathcal{C}(2)} \frac{1}{W(\beta, \beta')^3} \mathrm{d}\beta \mathrm{d}\beta' = 6 \Vol(\widetilde{\mathcal{S}}_1^+).
\end{equation}
Using the same coordinates as above, we note that $\widetilde{\mathcal{S}}_1^+$ is given by $rr'W(\beta,\beta')\leq 1$ and $e^{-1} < r/r' \leq 1$. Substituting $t=rr'$, $q=r/r'$, so that the volume element becomes $\mathrm{d} \alpha \, \mathrm{d} \alpha' = r^2r'^2\,\mathrm{d} r \, \mathrm{d}r' \, \mathrm{d} \beta \, \mathrm{d} \beta' =t^2/(2q) \mathrm{d}t \, \mathrm{d}q \, \mathrm{d} \beta \, \mathrm{d} \beta'$, we obtain
\begin{equation*}
	\Vol(\widetilde{\mathcal S}_1^+) =\int_{\mathcal{C}(2)} \mathrm{d} \beta \int_{\mathcal{C}(2)} \mathrm{d}\beta'\int_0^{1/W(\beta,\beta')}t^2\,\mathrm{d}t \int_{e^{-1}}^{1}\frac{\mathrm{d} q}{2q} =\frac{1}{6} \int_{\mathcal{C}(2)} \int_{\mathcal{C}(2)} \frac{\mathrm{d} \beta \mathrm{d} \beta'}{W(\beta,\beta')^3},
\end{equation*}
which shows \eqref{eq:VolTVolS1} and hence (D1).

Finally, (D2) can be proven by a similar parametrization argument, following Schmidt and employing \eqref{eSchmidtSqueeze}; we omit the argument here.
\end{proof}

\providecommand{\bysame}{\leavevmode\hbox to3em{\hrulefill}\thinspace}

\end{document}